\documentclass[12pt,reqno]{amsart}

\usepackage{amsmath,amsfonts,amsthm,amssymb,amsxtra}
\usepackage{bbm} % to get \1
\usepackage{enumerate}   
\usepackage[parfill]{parskip}    % Activate to begin paragraphs with an empty line rather than an indent
\usepackage[colorlinks=true,hypertexnames=false]{hyperref}
\hypersetup{urlcolor=blue, citecolor=blue}
\usepackage{tikz}

\newtheorem{theorem}{Theorem}[section]
\newtheorem{proposition}[theorem]{Proposition}
\newtheorem{lemma}[theorem]{Lemma}
\newtheorem{corollary}[theorem]{Corollary}

\theoremstyle{definition}

\newtheorem{definition}[theorem]{Definition}

\theoremstyle{remark}

\newtheorem{remark}[theorem]{Remark}

\theoremstyle{plain}
\newtheorem{theoremalpha}{Theorem}                     % creates its own counter "theoremalpha"
\numberwithin{equation}{section}

\renewcommand{\epsilon}{\varepsilon}

\newcommand{\loc}{{\rm loc}}

\newcommand{\N}{\mathbb{N}}

\renewcommand{\phi}{\varphi}
\newcommand{\R}{\mathbb{R}}

\newcommand{\Sph}{\mathbb{S}}

\newcommand{\eps}{{\epsilon}}

\begin{document}

\title[Delaunay-type solutions for the polyharmonic Yamabe equation]{Classification and non-degeneracy of Delaunay-type solutions to the polyharmonic Yamabe equation}

\author{Tobias K\"onig}
\address[Tobias K\"onig]{Institut für Mathematik, 
Goethe-Universität Frankfurt, 
Robert-Mayer-Str. 10, 60325 Frankfurt am Main, Germany}
\email{koenig@mathematik.uni-frankfurt.de}

\thanks{\copyright\, 2026 by the author. This paper may be reproduced, in its entirety, for non-commercial purposes. 
}

\maketitle
\thispagestyle{empty}

%%%%%%%%%%%%%%%%%%%%%%%%%%%%%%%%%%%%%%%%%%%%%%%%%%%%%%%%%%%%%%%%%%%%%%%%%%
%%%%%%%%%%%%%%%%%%%%%%%%%%%%%%%%%%%%%%%%%%%%%%%%%%%%%%%%%%%%%%%%%%%%%%%%%%

\begin{abstract}
 Let $k,n  \in \N$ with $1 \leq k < \frac{n}{2}$. We prove that there is a one-parameter family of periodic functions $(v_\eps)_{\eps \in (0, \eps_0]}$ such that all positive solutions to the polyharmonic Yamabe equation $(-\Delta)^k u = u^\frac{n+2k}{n-2k}$ on $\R^n \setminus \{0\}$ with a non-removable singularity are given by $u_{\eps, \tau}(x) = |x|^{-\frac{n-2k}{2}} v_\eps(\ln |x| + \tau)$. We also show that all these solutions are non-degenerate in the sense that the space of solutions (with an appropriate growth behavior) to the linearized equation about $u_{\eps, \tau}$  is spanned by the derivatives $\partial_\eps u_{\eps, \tau}$ and $\partial_\tau u_{\eps, \tau}$ for every $0 < \eps < \eps_0$. This extends a classical observation by Schoen \cite{Schoen} for $k=1$, a result by Frank and the author \cite{FK} for $k=2$, as well as a recent result by Jin, Liao and Xiong \cite{JLX-boundary, JLX-fractional} for the fractional Yamabe equation $(-\Delta)^\sigma u = u^\frac{n+2\sigma}{n-2 \sigma}$ on $\R^n \setminus \{0\}$ for $0 < \sigma < 1$. 
\end{abstract}

\section{Introduction and main results}

The Yamabe equation 
\begin{equation}
\label{yamabe_k=1}
-\Delta u = u^\frac{n+2}{n-2}, \quad u > 0 \quad \text{ on } \R^n 
\end{equation}
is one of the simplest and best-studied nonlinear elliptic PDEs. In particular, it is the Euler-Lagrange equation satisfied by suitably normalized positive minimizers $u \in \dot{H}^1(\R^n)$ of Sobolev's inequality $\|\nabla u\|_{L^2(\R^n)}^2 \geq S_n \|u\|_{L^\frac{2n}{n-2}(\R^n)}^2$ and has deep ties to geometry, in particular to the study of metrics of constant scalar curvature in the Yamabe problem. The only solutions $u \in C^2(\R^n)$ to \eqref{yamabe_k=1} are well known to be the Aubin-Talenti bubble $B(x) = c_n (1 + |x|^2)^{-\frac{n-2}{2}}$ up to translation and scaling \cite[Corollary 8.2]{CGS}, with $c_n = \bigl(n(n-2)\bigr)^{\frac{n-2}{4}}$.

\subsection{Singular solutions}
A new class of solutions to \eqref{yamabe_k=1} arises if $u$ is allowed to have a one-point singularity, i.e., for the equation
\begin{equation}
\label{yamabe_k=1_singular}
-\Delta u = u^\frac{n+2}{n-2}, \quad u > 0 \quad \text{ on } \R^n \setminus \{0\}
\end{equation} 
By a celebrated result of Caffarelli, Gidas and Spruck \cite{CGS} any such function with a non-removable singularity at $0$ must be radially symmetric. As observed by Schoen \cite{Schoen}, after transformation to logarithmic coordinates $u(x) = |x|^{-\frac{n-2}{2}} v(\ln |x|)$, standard ODE phase-plane analysis then allows to prove the following classification for solutions to \eqref{yamabe_k=1_singular}. 
\begin{theoremalpha}
\label{thm:schoen}
Let ${\eps_0} = (\frac{n-2}{2})^\frac{n-2}{2}$. There is a one-parameter family $(v_\eps)_{\eps \in (0, \eps_0]}$ of even positive periodic functions $v_\eps \in C^2(\R)$ with $v_\eps(0) = \min v_\eps = \eps$ and $v_\eps'(0) = 0$ such that the following holds. 
If $u$ solves \eqref{yamabe_k=1_singular} and has a non-removable singularity in the origin, then $u$ must be of the form 
\begin{equation}
\label{delaunay_k=1}
 u(x) = |x|^{-\frac{n-2}{2}} v_\eps(\ln |x| + \tau) \qquad \text{ for some } \eps \in (0, \eps_0], \quad \tau \in \R.
\end{equation}
\end{theoremalpha}

Solutions of the form \eqref{delaunay_k=1} are often referred to as \emph{Delaunay} (or alternatively \emph{Fowler}) \emph{solutions}. In geometric terms, they interpolate between the \emph{cylindrical solution} $u_{\eps_0} = \eps_0 |x|^{-\frac{n-2}{2}}$ and the \emph{spherical solution} $B(x)= c_n (1 + |x|^2)^{-\frac{n-2}{2}}$. Indeed, as $\eps \to 0$ one has $u_{\eps, T_\eps /2} \to B$ uniformly on compact subsets of $\R^n \setminus \{0\}$, where $T_\eps$ is the fundamental period of $v_\eps$; see \cite[Section~2]{KMPS}. 

The rigidity of singular solutions given by Theorem \ref{thm:schoen} has rich implications for local solutions and, through those, geometric constructions on manifolds: Indeed, every positive solution of the Yamabe equation on a punctured ball with a non-removable singularity is asymptotic to one of the Delaunay solutions \eqref{delaunay_k=1} \cite{CGS,KMPS}. Mazzeo and Pacard \cite{MP} used these solutions as local models to construct complete metrics of scalar curvature
$n(n-1)$ conformal to the round metric on $\Sph^n$ with any $m\geq 2$ prescribed points removed. For fixed punctures, the space of such metrics is locally an $m$-dimensional real analytic manifold near each nondegenerate metric \cite{MPU}.

For the classical Yamabe equation on a general smooth Riemannian manifold, every nonremovable isolated singularity is asymptotic to a Delaunay solution in dimensions $3\leq n\leq29$, while suprisingly there are counterexamples in dimension $n\geq30$, as shown very recently in \cite{HJWXZ-I,HJWXZ-II}. In a subsequent work \cite[Corollary~1.2]{HJWXZ-existence}, the same authors constructed complete metrics of constant positive scalar curvature
with Delaunay ends at any prescribed nonempty finite set of points on a closed connected manifold of positive Yamabe constant in a nonround conformal class, with arbitrarily prescribed ratios of the necksizes.

\subsection{Singular solutions to the polyharmonic Yamabe equation}

The second-order equation \eqref{yamabe_k=1_singular} has a natural extension to higher orders $2k < n$, for any integer $k$. For singular solutions, this extension reads
\begin{equation}
\label{yamabe_k_singular}
(-\Delta)^k u = u^\frac{n+2k}{n-2k}, \qquad u > 0 \quad \text{ on } \R^n \setminus \{0\}.
\end{equation}

Throughout this paper, we fix $k, n \in \N$ with $2 \leq k < \frac{n}{2}$ and set
\begin{equation}
p = \frac{n+2k}{n-2k}
\end{equation}
to be the exponent appearing in equation \eqref{yamabe_k_singular}.

We say that $u \in C^{2k}(\R^n \setminus \{0\})$ has a removable singularity if it can be extended to a $C^{2k}(\R^n)$ function across the origin. Every such solution to \eqref{yamabe_k_singular} is again uniquely given, up to translation and scaling, as the Aubin-Talenti-type bubble 
\begin{equation}
\label{bubble_k-yamabe}
u(x) = c_{n,k} (1 + |x|^2)^{-\frac{n-2k}{2}}, \qquad c_{n,k} = 2^\frac{n-2k}{2} \left(\frac{\Gamma(\frac{n}{2} + k)}{\Gamma(\frac{n}{2} - k)} \right)^\frac{n-2k}{4k},
\end{equation}
as shown in \cite[Theorem 1.3]{WX}. 

On the other hand, \eqref{yamabe_k_singular} clearly also admits singular solutions. An explicit one is the pure power solution $u(x) = \eps_0 |x|^{-\frac{n-2k}{2}}$ with 
\begin{equation}
\label{eps_0_def}
\varepsilon_0 = B^\frac{1}{p-1}, \qquad \text{ where } \quad B 
= \prod_{j=0}^{k-1}
  \left(\frac{n-2k}{2}+2j\right)^2. 
\end{equation}

The following theorem is the main result of this paper. It supplies the full classification of solutions to \eqref{yamabe_k_singular} with non-removable singularity.

\begin{theorem}
\label{thm:delaunay}
Fix $k, n \in \N$ with $2 k < n$, and let $\eps_0 > 0$ be given by \eqref{eps_0_def}.  There is a one-parameter family $(v_\eps)_{\eps \in (0, \eps_0]}$ of even positive periodic functions $v_\eps \in C^{2k}(\R)$ with $v_\eps(0) = \min v_\eps = \eps$ and $v_\eps'(0) = 0$ such that the following holds.  If $u$ solves \eqref{yamabe_k_singular} and has a non-removable singularity in the origin, then $u$ must be of the form 
\begin{equation}
\label{u_eps_tau_thm}
 u(x) = u_{\eps, \tau}(x) = |x|^{-\frac{n-2k}{2}} v_\eps(\ln |x| + \tau), \qquad \text{ for some } \eps \in (0, \eps_0], \, \tau \in \R. 
\end{equation}
Conversely, all functions $u_{\eps, \tau}$ of the form \eqref{u_eps_tau_thm} solve \eqref{yamabe_k_singular}.

If $\eps = \eps_0$, then $v_{\eps_0} \equiv \eps_0$. If $\eps  \in (0, \eps_0)$, then $v_\eps$ has fundamental period $T_\eps > 0$ and is strictly increasing on $(0, T_\eps/2)$. 

Moreover, $u_{\eps, \tau}$ is strictly decreasing as a function of $r=|x|$ with $u_{\eps, \tau}'(r) < 0$ for every $r > 0$. 
\end{theorem}

In analogy with the classical case from Theorem \ref{thm:schoen}, we refer to functions $u$ of the form \eqref{u_eps_tau_thm} as \emph{Delaunay-type solutions} (to equation \eqref{yamabe_k_singular}). 

For $k=1$, this is simply Theorem \ref{thm:schoen}. For $k=2$, Theorem \ref{thm:delaunay} has been proved in \cite{FK}. Theorem \ref{thm:delaunay} is new for $k \geq 3$, to the best of our knowledge.\footnote{For $k=3$, see the unpublished preprint \cite{AW}.}

We also mention that recently the analogous classification for the fractional Yamabe equation 
\begin{equation}
\label{yamabe_fractional}
(-\Delta)^\sigma u = u^\frac{n+2\sigma}{n-2 \sigma} \quad \text{ on } \R^n \setminus \{0\},
\end{equation}
with $n \geq 2$ and $0 < \sigma < 1$ with $\sigma < \frac{n}{2}$ has been obtained in \cite{JLX-boundary, JLX-fractional} (see also \cite{ADORW} for $\sigma<1$ close to $1$, and \cite{Bogo-class, Bogo-asym} for $\sigma = \frac{1}{2}$). 

Concerning existence results for orders $k > 2$, in \cite{JX} Delaunay-type solutions for the integral equation dual to \eqref{yamabe_fractional} are constructed for every fractional order $0 < \sigma < \frac{n}{2}$ and every large enough period length. See also \cite{DDGW} for the same kind of result for $0 < \sigma < 1$ with $\sigma < \frac{n}{2} - 1$, working directly on \eqref{yamabe_fractional}. Since the lower bound on the period length in these works is not explicit, it is unclear whether the family constructed there exhausts the entire family $(v_\eps)_{\eps \in (0, \eps_0]}$ obtained in Theorem \ref{thm:delaunay}. 

Let us finally mention that Delaunay solutions for a coupled Yamabe system, which turn out to admit a less rigid structure in the case of weak coupling, were studied very recently in \cite{Chen-Wei-Yang}.

For $k=2$, analogously to the result for $k=1$ mentioned above, the classification in \cite{FK} has been used to show that positive superharmonic solutions with a nonremovable singularity are asymptotic to a single Delaunay solution \cite{AndradeDoO}. In \cite{Rat} a refined expansion is obtained, including the first angular correction, when the associated conformal metric has positive scalar curvature.
The superharmonicity assumption is essential here, as recent
counterexamples in \cite{WYY} show. In the other direction, the authors of \cite{ACORS} used the Delaunay solutions to construct complete conformal metrics of constant positive $Q$-curvature with ends at prescribed points on a closed nondegenerate manifold of constant positive $Q$-curvature.
We are confident that Theorem \ref{thm:delaunay} provides an important prerequisite for the general higher-order case $3 \leq k < \frac{n}{2}$ and thus will enable future research in these directions.

\textit{Methods and ideas. } Let us discuss further the statement of Theorem \ref{thm:delaunay} and give an overview of the main ideas used in its proof, as well as the obstructions to overcome. The fact that every solution $u$ to \eqref{yamabe_k_singular} with a non-removable singularity must be radial is known; see \cite{Lin} for $k=2$ and \cite[Theorem 1.4]{DY} for general $1 \leq k < \frac{n}{2}$. Moreover, by \cite[Corollary 1.5]{DY} $u$ is bounded from above and below by a positive multiple of $|x|^{-\frac{n-2k}{2}}$, on all of $\R^n \setminus \{0\}$. Through an appropriate logarithmic change of variables \eqref{emden_fowler_trafo}, it therefore remains to classify bounded positive entire solutions $v$ to the ODE \eqref{ODE_v} corresponding to \eqref{yamabe_k_singular} under \eqref{emden_fowler_trafo}.  

Despite this reduction, the conclusion of Theorem \ref{thm:delaunay} is surprising at first sight when $k \geq 2$. Indeed, according to ODE uniqueness theory a radial solution to the $2k$-th-order equation \eqref{yamabe_k_singular} should a priori admit $2k$ degrees of freedom instead of only two parameters $\eps$ and $\tau$ as asserted in the theorem. In \cite{FK}, by exploiting the invariances of the resulting ODE \eqref{ODE_v}, the number of degrees of freedom for \emph{global} solutions to \eqref{yamabe_k_singular} on all of $\R^n \setminus \{0\}$ can be reduced to two (using an idea from \cite{vdB}): Together with the fact that the fourth-order differential operator factors as the product of two second order operators $-\frac{d^2}{dt^2} + a_i^2$, $i = 0,1$, one can perform iterated comparison principles applied to the difference $w = v_1 - v_2$  between two bounded solutions $v_i$ to the nonlinear ODE with $w(0) = w'(0) = 0$ to show that $w \equiv 0$.

On the contrary, for powers $k \geq 3$ and higher of the Laplace operator, the reduction from $2k$ to $2k-2$ degrees of freedom, which the naive extension of the argument from \cite{FK, vdB} provides, is insufficient to obtain a classification in terms of only two degrees of freedom via the same argument. The present paper closes this gap. 

Despite the new ideas developed here, our proof strategy retains the general shape and many of the main ideas from \cite{FK}. Indeed, first and foremost, the structural factorization property turns out to be shared by the higher order operator $\mathcal P$, see Proposition \ref{proposition:green} below. To overcome the mentioned problem with the excess degrees of freedom, the key objects we instead turn to are the sign changes of the difference $w = v_1 - v_2$. While this study of sign changes has no analogue in \cite{FK}, it admits a proof very similar in spirit to \cite{FK} in that it principally relies on the factorization of $\mathcal P$ and elementary maximum principles, at least in the case when $w$ changes sign only finitely often: see the proof of Propositions \ref{proposition:finite_sign_changes} and \ref{proposition:shooting-comparison} below. In the hardest case of the uniqueness proof in Section \ref{section:uniqueness}, where $w$ changes sign infinitely often, we resort to a different argument, namely integrating the equation for $w$ against an orthogonal test function built from translates of the fundamental solution $G$ of $\mathcal P$ which follows exactly the sign changes of $w$. This is vaguely reminiscent of an argument used in \cite{CGNT, FL} for a similar purpose, namely proving nondegeneracy of solutions to a nonlinear PDE, although there the functions in question have only one sign change and the test function is not built from the fundamental solution. 

More broadly speaking, some of the ideas underlying this new approach are quite classical, namely the variation-diminishing property of the fundamental solution \cite[Theorem~1]{Schoenberg1950} (see Lemma \ref{lem:variation-diminishing} below), as well as the notion of weak Chebyshev spaces from approximation theory (see Lemma \ref{lemma:G_signchanges} and Step 2 of the proof of Proposition \ref{proposition:w_equiv_0} and the references given there), although they do not seem to have been applied together in a context related to the present one.

In Section \ref{section:shooting} we provide the counterpart to the uniqueness statement proved in Section \ref{section:uniqueness}, namely we prove that for every admissible necksize $\eps \in (0, \eps_0)$ there exists a Delaunay-type solution with $v_\eps(0) = \eps = \min v_\eps$. Like in \cite{FK}, the proof proceeds by a shooting argument and makes essential use of the uniqueness statement proved before. Since due to the higher order $2k$, there are several free shooting parameters, the elementary connectedness argument from \cite{FK} needs to be replaced by a more refined topological argument, in our case Brouwer's fixed point theorem. 

Let us finally mention that the existence of a conserved Hamiltonian energy for the nonlinear ODE \eqref{ODE_v} with $k=1,2$, which is crucially used in \cite{FK} to ensure boundedness of solutions, also extends to higher order: e.g., for $k=3$, see \cite[Section 2.5]{AW}. Since the boundedness of every positive entire solution, for every order $1 \leq k < \frac{n}{2}$, is already shown (by a different method) in the recent paper \cite{DY}, and since we can show the boundedness of the shooting solution by comparison rather than extending the energy argument of \cite{FK},  the conserved energy of \eqref{ODE_v} plays no role in our arguments here.

\subsection{Nondegeneracy}

For many refined questions that concern asymptotics near a Delaunay-type solution $u_{\eps,\tau}$, it is of interest to control the solutions to the linearization
\begin{equation}
\label{yamabe_k_linearized}
    (-\Delta)^k\phi = p u_{\eps,\tau}^{p-1}\phi
    \qquad \text{on } \R^n\setminus\{0\}
\end{equation}
 of equation \eqref{yamabe_k_singular} about $u_{\eps, \tau}$, at least under a certain growth assumption. 
 
One natural such growth assumption is the following: For a function $\phi$ on $\R^n\setminus\{0\}$, let us write
\begin{equation}
\label{emden_fowler_nonradial}
 w(t,\theta)
    = e^{\frac{n-2k}{2}t}\phi(e^t\theta),
    \qquad (t,\theta)\in\R\times\Sph^{n-1}.
\end{equation}
We say that $\phi$ has \emph{subexponential growth in logarithmic
coordinates} if $w$ has subexponential growth in $t$ in the following sense: for every $\delta>0$ there is $C_\delta<\infty$ such that
\begin{equation}
\label{subexp}
 \|w(t,\cdot)\|_{L^2(\Sph^{n-1})}
    \leq C_\delta e^{\delta|t|}
    \qquad \text{for all } t\in\R.
\end{equation}
   
   The following theorem completely describes all solutions to \eqref{yamabe_k_linearized} with subexponential growth in logarithmic coordinates. 

\begin{theorem}[Nondegeneracy of Delaunay solutions]
\label{thm:nondegeneracy}
For  $u_{\eps,\tau}$ as in 
Theorem~\ref{thm:delaunay}, with $\eps\in(0,\eps_0]$ and $\tau\in\R$, consider a solution  $\phi\in C^{2k}(\R^n\setminus\{0\})$ to the linearized equation \eqref{yamabe_k_linearized}
with subexponential growth in logarithmic coordinates.

\begin{enumerate}[(i)]
\item Let $v_\eps$ and $T_\eps$ be as in Theorem \ref{thm:delaunay}. Then the maps $\eps\mapsto v_\eps$ and $\eps \mapsto T_\eps$ are continuously differentiable on
$(0,\eps_0)$. 

\item If $0<\eps<\eps_0$, then $\varphi$ is a linear combination of 
\[
    \partial_\tau u_{\eps,\tau}
    \qquad\text{and}\qquad
    \partial_\eps u_{\eps,\tau}.
\]

\item
If $\eps=\eps_0$, then $\varphi$ is a linear combination of 
\[
    |x|^{-\frac{n-2k}{2}}\cos(\omega\ln|x|)
    \qquad\text{and}\qquad
    |x|^{-\frac{n-2k}{2}}\sin(\omega\ln|x|),
\]
where $\omega>0$ is the unique solution of
\[
    \prod_{j=0}^{k-1}
    \left(\left(\frac{n-2k}{2}+2j\right)^2+\omega^2\right)
    = pB,
\]
and $B$ is as in \eqref{eps_0_def}.
\end{enumerate}
\end{theorem}

For $k=1$, the nondegeneracy of Delaunay solutions stated in Theorem \ref{thm:nondegeneracy} was proved by Mazzeo, Pollack and Uhlenbeck \cite[Section~2]{MPU}.  The variations $\partial_\tau u_{\eps,\tau}$ and $\partial_\eps u_{\eps,\tau}$ enter both the construction of complete metrics of constant positive scalar curvature on spheres with prescribed punctures \cite{MP} and the local description of the moduli
space of such metrics \cite{MPU}. A further application of non-degeneracy concerns the behavior near an isolated singularity. Korevaar, Mazzeo, Pacard and Schoen \cite{KMPS} used the decay rates of the nonradial solutions to \eqref{yamabe_k_linearized} to identify the first angular correction to the Delaunay profile; see also \cite{HLL} for a subsequent asymptotic expansion to arbitrary order. Theorem \ref{thm:nondegeneracy} provides an important tool to study these questions for higher order; for $k=2$, see \cite{Rat, CRS}. 

\textit{Methods and ideas. } We prove Theorem \ref{thm:nondegeneracy} in Section \ref{section:nondeg}. Following the classical proof for $k=1$, we rely on decomposing the solution $\varphi$ of \eqref{yamabe_k_linearized} into radial factors $\varphi_\ell$ times spherical harmonics on $\mathbb S^{n-1}$ of degree $\ell \geq 0$. Since $u_{\eps, \tau}$ is radial, equation \eqref{yamabe_k_linearized} splits into an ODE for each $w_\ell$ corresponding to $\varphi_\ell$ via \eqref{emden_fowler_nonradial}, whose differential operator $\mathcal P_\ell$ depends on $\ell$; see \eqref{linearized_ODE_ell}. 

For $\ell = 0$, it can be checked that $v_\eps'$ and $\partial_\eps v_\eps$ are two linearly independent solutions to that ODE. Since $\mathcal P_0 = \mathcal P$, the operator considered in Section \ref{section:uniqueness}, the uniqueness statement proved there shows that these are all subexponential solutions for $\ell = 0$. For $\ell \geq 2$, like in the case $k=1$ a (higher-order) comparison argument with the exponentially growing function $\cosh t$, using the explicit coefficients of $\mathcal P_\ell$, can be used to exclude subexponential solutions. 

The remaining and hardest case is $\ell =1$, for which the same 'easy' comparison does not work. On the other hand, for $\ell = 1$ two explicit ODE solutions $h_\pm$ can be obtained from translations of $u_{\eps, \tau}$ in $\R^n$. These are exponentially growing. The crucial additional difficulty is that unlike for $k=1$ they do not yet span the whole space of $\ell =1$ solutions. We therefore perform a refined comparison argument with the function $h_+ + h_-$, which grows exponentially as $|t| \to \infty$, to exclude subexponential solutions also in $\ell = 1$. (The proof as written in Section \ref{section:nondeg} uses comparison with $h_+ + h_-$ for all degrees $\ell \geq 1$ for the sake of a unified presentation. The comparison argument using $\cosh t$ for $\ell \geq 2$ is explained in Remark \ref{remark:ellgeq2}.)

\subsection*{AI usage statement}
This paper grew out of a series of exchanges with large language models, essentially ChatGPT 6.1 and 6.2 Astra. Based on the author's suggestions and input ideas, the models proposed proof strategies and drafted arguments, which were questioned, checked, revised, simplified and improved by the author over the course of these exchanges. In particular, one crucial and non-trivial goal of these exchanges was to produce a proof that would be readable and appealing to a PDE-minded audience and that would be, as far as possible, a natural continuation of the proof for $k=2$ in \cite{FK}. ChatGPT was also used for literature research and for checking the final manuscript for consistency and typos. In preparing the final version, the arguments obtained from the exchanges with ChatGPT have been completely reorganized, thoroughly verified and rewritten in the author's own words. 

The author takes full responsibility for the paper, for its exposition, its citations and its mathematical content.

\subsection*{Acknowledgments}

The author's research is supported by the Deutsche Forschungsgemeinschaft (DFG, German Research Foundation) – project number 555837013. Moreover, support by the Controlware Foundation, the Johanna Quandt Young Academy and the Alfons und Gertrud Kassel Foundation is gratefully acknowledged. 

The author thanks J. H. Andrade, R. Frank and J. Ratzkin for many interesting discussions about the problems treated in this paper.

\section{Preliminaries and notation}

The following fundamental proposition reduces $u$ to the ODE which we will analyze in the following. 
%
%\begin{proposition}
%\label{proposition:emden-fowler}
%Let $u \in C^{2k}(\R^n \setminus \{0\})$ be a solution to \eqref{yamabe_k_singular} with a non-removable singularity at the origin. Then $u$ is radially symmetric and strictly decreasing about the origin. Defining $v \in C^{2k}(\R)$ by
%\begin{equation}
%\label{emden_fowler_trafo}
%u(x)= |x|^{-\frac{n-2k}{2}} v(\ln |x|), 
%\end{equation}
%$v$ satisfies the equation 
%\begin{equation}
%\label{ODE_v} \mathcal P v = v^p \qquad \text{ on } \R,
%\end{equation}
%where the differential operator $\mathcal P$ is given by 
%\begin{equation}
%\label{P_def}
%\mathcal P = \prod_{j=0}^{k-1} (-\frac{d^2}{dt^2} + a_j^2), \qquad \text{ with } a_j := \frac{n-2k}{2} + 2j. 
%\end{equation}
%Moreover, either $v$ is a translate of the spherical solution 
%\begin{equation}
%\label{spherical_solution}
%V(t) = A \cosh(t)^{-a_0}, \qquad \text{ with } A^{p-1} = \prod_{j=0}^{k-1} a_j(a_j+1) = \frac{\Gamma(\frac{n}{2} + k)}{\Gamma(\frac{n}{2} - k)},
%\end{equation}
%or there are $0 < c_1 < c_2 < \infty$ depending on $v$ such that $c_1 \leq v(t) \leq c_2$ for all $t \in \R$. 
%\end{proposition}
%Of course, the spherical solution $V$ corresponds, under the change of variables \eqref{emden_fowler_trafo}, precisely to the Aubin-Talenti bubble \eqref{bubble_k-yamabe} which solves \eqref{yamabe_k_singular} on all of $\R^n$.  
%
%\begin{proof}
%\texttt{Add proof. }
%\end{proof}

\begin{proposition}
\label{proposition:emden-fowler}
Let $u\in C^{2k}(\R^n\setminus\{0\})$ be a positive solution of \eqref{yamabe_k_singular}. If the singularity at the origin is non-removable, then $u$ is radial about the origin and strictly decreasing in $|x|$.

For any $u$ radial about the origin, the change of variables
\begin{equation}
\label{emden_fowler_trafo}
    u(x)=|x|^{-\frac{n-2k}{2}}v(\ln|x|)
\end{equation}
takes \eqref{yamabe_k_singular} into
\begin{equation}
\label{ODE_v}
    \mathcal P v=v^p \qquad\text{on }\R,
\end{equation}
and conversely, where
\begin{equation}
\label{P_def}
    \mathcal P=\prod_{j=0}^{k-1}
        \left(-\frac{d^2}{dt^2}+a_j^2\right),
    \qquad a_j=\frac{n-2k}{2}+2j.
\end{equation}
For such a radial solution, if the singularity is removable,
$v$ is a translate of
\begin{equation}
\label{spherical_solution}
    V(t)=A\cosh(t)^{-a_0}, \qquad
    A^{p-1}=\prod_{j=0}^{k-1}a_j(a_j+1)
    =\frac{\Gamma(\frac n2+k)}{\Gamma(\frac n2-k)}.
\end{equation}
If it is non-removable, there are constants $c_1, c_2 > 0$ such that 
\begin{equation}
\label{v_bounded}
c_1\leq v(t)\leq c_2 \quad \text{ for all } t \in \R. 
\end{equation} 
\end{proposition}

\begin{proof}
In the non-removable case, \cite[Theorem~1.4 and Corollary~1.5]{DY} give radial symmetry, monotonicity in $|x|$, and the bounds $c_1\leq |x|^{a_0}u(x)\leq c_2$ on $\R^n\setminus\{0\}$. Equality at two distinct radii would make $u$ constant on an annulus, contrary to $(-\Delta)^ku=u^p>0$, so the monotonicity is strict.

A proof for the equivalence between $\mathcal P$ and $(-\Delta)^k$ can be found in \cite{EK}. A short direct proof can be sketched as follows: For $h \in C^{2k}(\R)$, computing the Laplacian in radial coordinates we get 
\[
    -\Delta\bigl(r^{-\alpha}h(\ln r)\bigr)
    =r^{-\alpha-2}
       \bigl[(\alpha-\frac{d}{dt})(n-2-\alpha+ \frac{d}{dt})h\bigr](\ln r).
\]
Apply this identity successively with $\alpha=a_0,\ldots,a_{k-1}$. Since $n-2-a_j=a_{k-1-j}$, the commuting first-order factors pair to give $\mathcal P$. Since $a_0p=a_0+2k$, the powers of $r$ arising on the two sides of \eqref{yamabe_k_singular} agree. This proves the claimed equivalence.

Finally, suppose that $u$ is radial about the origin and extends across it as a $C^{2k}$ function. From \cite[Theorem~2.8]{DY} it follows that $u(0) > 0$ unless $u \equiv 0$. Thus the extension is positive also at zero. It solves $(-\Delta)^k u = u^p$ also in $0$ by continuity. By \cite[Theorem~1.3]{WX} $u$ must be a translated and scaled version of the bubble \eqref{bubble_k-yamabe}. By radiality, it must be centered at the origin. Thus there is $\lambda>0$ such that 
\[
    u(r)=c_{n,k}\left(\frac{\lambda}{1+\lambda^2r^2}\right)^{a_0}, \, \text{ or equivalently } 
    \,
    v(t)=2^{-a_0}c_{n,k}\cosh(t+\ln\lambda)^{-a_0}.
\]
By \eqref{bubble_k-yamabe}, $2^{-a_0}c_{n,k}=A$.
\end{proof}

For some of our arguments, we will make use of the fundamental solution $G$ associated to the differential operator $\mathcal P$ introduced in Proposition \ref{proposition:emden-fowler}. Its relevant properties are collected in the following proposition. 

\begin{proposition}
[Fundamental solution]
\label{proposition:green}
Let $\mathcal P$ and $a_0 < ... < a_{k-1}$ be given by \eqref{P_def}. 
There is a unique fundamental solution $G$ satisfying
$\mathcal P G=\delta_0$ in $\mathcal D'(\mathbb R)$ and
$G(t)\to0$ as $|t|\to\infty$. It has the following properties.

\begin{enumerate}[(i)]
\item 
Writing $g_b(t)=e^{-b|t|}/(2b)$ for $b>0$, we have
\[
  G=g_{a_0}*\cdots*g_{a_{k-1}}.
\]
In particular, $G$ is even and strictly positive, and
$\int_{\mathbb R}G(t)\,dt=B^{-1}$, with $B$ given by \eqref{eps_0_def}. Moreover,
\[
  G\in C^{2k-2}(\mathbb R)\cap C^\infty(\mathbb R\setminus\{0\}).
\]
For every $0\le\gamma<a_0$ and $0\le r\le 2k-1$, the weak
derivative $G^{(r)}$ satisfies
\[
  \int_{\mathbb R}e^{\gamma|t|}|G^{(r)}(t)|\,dt<\infty.
\]

\item 
Let $0\le\gamma<a_0$ and let $f$ be measurable with
$|f(t)|\le C e^{\gamma|t|}$ almost everywhere. Then $u=G*f$ is the
unique distributional solution of $\mathcal P u=f$ satisfying
$|u(t)|\le C' e^{\gamma|t|}$ almost everywhere for some $C'>0$.
For $0\le r\le 2k-1$, its weak derivative $u^{(r)}$ has the
continuous representative
\[
  u^{(r)}(x)=\int_{\mathbb R}G^{(r)}(x-t)f(t)\,dt,
  \qquad x\in\mathbb R,
\]
and the integral converges absolutely. In particular, by evenness of $G$,
\[
  u(x)=\int_{\mathbb R}G(t-x)f(t)\,dt,
  \qquad
  u'(x)=-\int_{\mathbb R}G'(t-x)f(t)\,dt.
\]
\end{enumerate}
\end{proposition}

This proposition and its proof can be considered well known. Since these properties of $G$ are important in the following, and since the setting of $2k$-order equations may be slightly unusual, we provide a detailed proof for the reader's convenience. 

\begin{proof}
Set $G=g_{a_0}*\cdots*g_{a_{k-1}}$. Since each $g_{a_j}$ is even,
strictly positive and integrable, so is $G$. With the convention
$\widehat h(\xi)=\int_\R e^{-it\xi}h(t)\,dt$, direct integration gives
$\widehat g_b(\xi)=(b^2+\xi^2)^{-1}$. Hence
\[
    \widehat G(\xi)=\prod_{j=0}^{k-1}(a_j^2+\xi^2)^{-1}.
\]
In particular, $\int_\R G=\widehat G(0)=B^{-1}$ and
$\widehat{\mathcal PG}=1=\widehat{\delta_0}$, so
$\mathcal PG=\delta_0$ in distributions. Moreover,
$\xi^r\widehat G\in L^1(\R)$ for $0\leq r\leq 2k-2$.
Differentiating the Fourier inversion formula under the integral
therefore gives $G\in C^{2k-2}(\R)$.

Since the $a_j$ are distinct, partial fractions give constants $c_j$
such that
\[
    \widehat G(\xi)=\sum_{j=0}^{k-1}\frac{c_j}{a_j^2+\xi^2},
    \qquad\text{and hence}\qquad
    G(t)=\sum_{j=0}^{k-1}c_j\frac{e^{-a_j|t|}}{2a_j}.
\]
Thus $G$ is smooth on each half-line and tends to zero at both ends.
Since $G^{(2k-2)}$ is continuous at zero, integration by parts on
the two half-lines shows that its weak derivative agrees almost
everywhere with its classical derivative there. Consequently,
\[
    |G^{(r)}(t)|\leq C_r e^{-a_0|t|}
    \qquad (t\neq0,\ 0\leq r\leq 2k-1).
\]
This gives the weighted integrability in~(i).

For~(ii), define $u=G*f$. For every $M>0$ and $0\leq r\leq 2k-1$,
the preceding bound gives, for $|x|\leq M$ and almost every $t$,
\[
    |G^{(r)}(x-t)f(t)|
    \leq C_{M,r}e^{-(a_0-\gamma)|t|}.
\]
Thus $G^{(r)}*f$ converges absolutely and is continuous by dominated
convergence, since $G^{(r)}$ is continuous away from zero. Also,
\[
    |u(x)|\leq C e^{\gamma|x|}
        \int_\R |G(s)|e^{\gamma|s|}\,ds .
\]

Let $\varphi\in C_c^\infty(\R)$. By Fubini's theorem and the
definition of the weak derivative of $G$,
\[
\begin{aligned}
    (-1)^r\int_\R u(x)\varphi^{(r)}(x)\,dx
    &=\int_\R f(t)\left((-1)^r\int_\R
        G(s)\varphi^{(r)}(s+t)\,ds\right)dt\\
    &=\int_\R f(t)\left(\int_\R
        G^{(r)}(s)\varphi(s+t)\,ds\right)dt
     =\int_\R (G^{(r)}*f)(x)\varphi(x)\,dx .
\end{aligned}
\]
This proves the asserted derivative formulas. The same calculation
with $\mathcal P$ in place of the derivative gives
\[
    \int_\R u(x)\mathcal P\varphi(x)\,dx
    =\int_\R f(t)\left(\int_\R
        G(s)(\mathcal P\varphi)(s+t)\,ds\right)dt
    =\int_\R f(t)\varphi(t)\,dt,
\]
where the last equality is $\mathcal PG=\delta_0$ tested against
$s\mapsto\varphi(s+t)$. Hence $\mathcal Pu=f$ in distributions.
The last two formulas in~(ii) follow from the evenness of $G$
and the oddness of $G'$.

Finally, suppose that $\mathcal Pw=0$ in distributions and that
$|w(t)|\leq C e^{\gamma|t|}$. Convolving with a compactly supported
standard mollifier gives a smooth solution of the same homogeneous
equation with the same growth rate. Every such solution is a linear
combination of $e^{\pm a_jt}$, $0\leq j\leq k-1$. Since
$\gamma<a_0$, the growth bound at $+\infty$ excludes the positive
exponents and the bound at $-\infty$ excludes the negative ones.
Thus every mollification of $w$ vanishes, and hence $w=0$.
This proves the claimed uniqueness in~(ii). The same argument with $\gamma=0$
gives the claimed uniqueness of the decaying fundamental solution.
\end{proof}

We end this preliminary section with three simple observations on the behavior of a solution $v$ to \eqref{ODE_v}.

\begin{lemma}
\label{lemma:limits}
Let
$v\in C^{2k}(\mathbb R)$ be a bounded positive solution of \eqref{ODE_v}.
If the limit of $v(t)$ as $t\to+\infty$ or as $t\to-\infty$
exists, then that limit belongs to
$\{0,\varepsilon_0\}$, with $\eps_0$ as in \eqref{eps_0_def}. 
\end{lemma}

\begin{proof}
We apply Proposition~\ref{proposition:emden-fowler} to the radial solution defined by \eqref{emden_fowler_trafo}. Let $L_\pm = \lim_{t \to \pm\infty} v(t)< \infty$. By Proposition~\ref{proposition:green},
\[
    v(t)=\int_\R G(s)v(t-s)^p\,ds.
\]
Letting $t$ tend to $\pm \infty$, dominated convergence gives $L_\pm=L_\pm^p\int_\R G$. Since $\int_\R G = B^{-1}$ by Proposition \ref{proposition:green}, it follows that $L_\pm=0$ or
$L_\pm=B^{1/(p-1)}=\eps_0$.
\end{proof}

\begin{lemma}
\label{lemma:max-min}
Let $v \in C^{2k}(\R)$ be a bounded positive solution of \eqref{ODE_v} and let $\eps_0$ be defined by \eqref{eps_0_def}. Then we have 
\[ \inf_\R v < \eps_0 < \sup_\R v \]
unless $v \equiv \eps_0$. 
\end{lemma}

\begin{proof}
Choose $0\leq\chi\in C_c^\infty(\R)$ equal to one on $[-1,1]$,
and set $\chi_R(t)=\chi(t/R)$, and let $B$ be given by \eqref{eps_0_def}. Since $\mathcal P-B$ contains
only derivatives of order at least two, integration by parts gives
\[
    \left|\int_\R (v^p-Bv)\chi_R\,dt\right|
    =\left|\int_\R v(\mathcal P-B)\chi_R\,dt\right|
    \leq \|v\|_\infty\|(\mathcal P-B)\chi_R\|_1
    =\mathcal O(R^{-1}).
\]
If $v^p-Bv$ has one sign, the left side bounds the integral of
$|v^p-Bv|$ on every fixed compact interval for all large $R$.
Letting $R\to\infty$ gives $v^p=Bv$ everywhere, hence
$v\equiv\eps_0$ by positivity. Otherwise $v^p-Bv$ takes both
signs, so $v$ takes values on both sides of $\eps_0$.
\end{proof}

\begin{lemma}
\label{lemma:critical_pts_isolated}
Let $v\in C^{2k}(\mathbb R)$ be a positive solution of \eqref{ODE_v}. Then all critical points of $v$ are isolated unless $v \equiv \eps_0$, with $\eps_0$ given by \eqref{eps_0_def}. 
\end{lemma}

\begin{proof}
Suppose that the critical points of $v$ accumulate at some
$t_*\in\mathbb R$. By repeated application of the mean value theorem, it follows that
the zeros of each of $v',v'',\ldots,v^{(2k)}$ accumulate at $t_*$ as well. 
Hence
\[
  v'(t_*)=v''(t_*)=\cdots=v^{(2k)}(t_*)=0.
\]
Set $c=v(t_*) > 0$. Evaluating $\mathcal Pv=v^p$ at $t_*$ gives
$Bc=c^p$, where $B=\prod_{j=0}^{k-1}a_j^2$. From $c > 0$ it follows $c  =\eps_0$, and hence $v \equiv \eps_0$ by initial-value uniqueness for equation \eqref{ODE_v}.
\end{proof}

%\section{Boundedness of solutions}
% Already done in the literature

\section{Uniqueness from two initial values}
\label{section:uniqueness}

The main goal of this section is to prove the surprising fact that two initial values completely determine an entire solution $v \in C^{2k}(\R)$ to the nonlinear ODE \eqref{ODE_v}. Indeed, like in \cite{FK}, this fact is the conceptual backbone of the classification proof of Theorem \ref{thm:delaunay}.

\begin{theorem}
\label{theorem:two_IV_uniqueness}
Let $v_1, v_2 \in C^{2k}(\R)$ be two bounded positive solutions to \eqref{ODE_v} and suppose that there exists $t_0 \in \R$ such that 
\[ v_1(t_0) = v_2(t_0), \qquad v_1'(t_0) = v_2'(t_0). \]
Then $v_1 \equiv v_2$. 
\end{theorem}

As a direct consequence, we obtain the symmetry of $v$ about every critical point. This will easily imply that every $v$ with at least two critical points must be periodic (see the proof of Theorem \ref{thm:delaunay} below). 

\begin{corollary}
\label{corollary:reflection_symmetry}
Let $v \in C^{2k}(\R)$ be a bounded positive solution to \eqref{ODE_v} and suppose that $v'(t_0) = 0$ for some $t_0 \in \R$. Then $v$ is reflection-symmetric about $t_0$, that is, 
\[ v(t_0 + t) = v(t_0 - t) \qquad \text{ for all } t \in \R. \]
\end{corollary}

\begin{proof}
Apply Theorem \ref{theorem:two_IV_uniqueness} to $v_1(t) = v(t)$ and $v_2(t) = v(2 t_0 - t)$. 
\end{proof}

With Corollary \ref{corollary:reflection_symmetry} as the crucial ingredient at hand, we can give a short proof of our main result, Theorem \ref{thm:delaunay}. 

\begin{proof}
[Proof of Theorem \ref{thm:delaunay}]
Let $u$ be a solution to \eqref{yamabe_k_singular} with a non-removable singularity, and define $v$ by $u(x) = |x|^{-\frac{n-2k}{2}} v(\ln |x|)$. By Proposition \ref{proposition:emden-fowler}, $u$ is radial and strictly decreasing in $|x|$, and $v$ is a bounded positive solution to \eqref{ODE_v}. 

If $v \equiv \eps_0$, there is nothing left to show, so let us assume $v \not \equiv \eps_0$ in the following.  

If $v$ has no critical point, then (after possibly replacing $v(t)$ by $v(-t)$) $v$ is strictly increasing on $\R$. By Lemma \ref{lemma:limits} and the strict monotonicity we must have $\lim_{t \to -\infty} v(t) = 0$. This contradicts the lower bound $v \geq c_1 > 0$ from \eqref{v_bounded}. 

If $v$ has precisely one critical point $t_0$, Corollary \ref{corollary:reflection_symmetry} implies that $v$ is even about $t_0$. Since $v$ is monotone on the half-lines $(-\infty, t_0]$ and $[t_0, \infty)$, together with evenness we conclude from Lemma \ref{lemma:limits} that either $\lim_{t \to \pm \infty} v(t) = 0$ or $\lim_{t \to \pm \infty} v(t) = \eps_0$. In the first case, we have a contradiction to the lower bound $v \geq c_1 > 0$ from \eqref{v_bounded}. In the second case, by monotonicity and evenness of $v$ we find that either $v > \eps_0$ on all of $\R$ or $v < \eps_0$ on all of $\R$. Either possibility contradicts Lemma \ref{lemma:max-min}. 

Thus, we may suppose that $v$ has at least two critical points.  Let $t_0$ be one of them. By Lemma \ref{lemma:critical_pts_isolated}, $t_0$ is isolated unless $v \equiv \eps_0$. By Corollary \ref{corollary:reflection_symmetry}, $v$ is even about $t_0$. Let $t_1 > t_0$ be the next critical point of $v$ to the right of $t_0$. By evenness, $t_{-1} := 2 t_0 - t_1$ is the next critical point of $v$ to the left of $t_0$. Moreover, $v$ is strictly monotone on $(t_0, t_1)$ (and on $(t_{-1}, t_0)$) by the choice of $t_1$ as the next critical point. 

From this point, it is easy to conclude that $v$ is periodic of period $T := t_1 - t_{-1} = 2 (t_1 - t_0)$ by repeatedly applying Corollary \ref{corollary:reflection_symmetry}. Indeed, $v$ is also even about $t_1$ by Corollary \ref{corollary:reflection_symmetry}. Thus $t_2 = t_0 + T$ and $t_3 = t_1 + T$ are critical points of $v$ and, for every $t \in (t_1, t_1 + T)$ we have 
\[ v(t) = v(2t_1 - t) = v(2t_0 - (2 t_1 - t)) = v(t - T), \]
where we used symmetry about $t_1$ and $t_0$. 
Iterating this procedure gives the claimed periodicity of $v$.

Up to translating $v$, we may assume that $v'(0) = v'(T/2) = 0$ and that $v(0) < v(T/2)$. By the above, $v$ is strictly increasing on $(0, T/2)$. In particular, $v(0) = \min v$. By Lemma \ref{lemma:max-min} we must have $\eps:=v(0) \in (0, \eps_0)$. 

Finally, if $v_1, v_2$ are two bounded positive solutions to \ref{ODE_v} with $v_i(0) = \eps$ and $v_i'(0) = 0$, then Theorem \ref{theorem:two_IV_uniqueness} implies that $v_1 \equiv v_2$. 

Conversely, we show in Theorem \ref{theorem:shooting} below that for every $\eps \in (0, \eps_0)$ there exists a periodic solution $v_\eps \in C^{2k}(\R)$ to \eqref{ODE_v} with $v_\eps(0) = \min v_\eps = \eps$ and $v_\eps'(0) = 0$. Finally, by Theorem \ref{theorem:shooting} we have $|v_\eps'| < a_0 v_\eps$. By \eqref{emden_fowler_trafo} we find $u_{\eps,0}'(r)=r^{-a_0-1}\bigl(v_\eps'(\ln r)-a_0v(\ln r)\bigr) < 0$ for every $r = |x| > 0$. Since $u_{\eps, \tau}$ is a dilation of $u_{\eps,0}$, we have as well $u_{\eps, \tau}'(r) < 0$ for every $r > 0$ and every $\tau \in \R$. This completes the proof of Theorem \ref{thm:delaunay}. 
\end{proof}

To prove Theorem \ref{theorem:two_IV_uniqueness}, we consider the equation satisfied by the difference $w := v_1 - v_2$, namely
\begin{equation}
\mathcal P w(t) = q(t) w(t) \quad \text{ on } \R, \qquad \text{ with } q = \begin{cases}
\displaystyle\frac{v_1(t)^p-v_2(t)^p}{v_1(t)-v_2(t)},
& \text{if } v_1(t)\ne v_2(t),\\[6pt]
p\,v_1(t)^{p-1}, & \text{if } v_1(t)=v_2(t).
\end{cases}
\end{equation}
Since $v_1, v_2$ are positive and bounded, and $t \mapsto t^p$ is strictly increasing on $(0, \infty)$, $q$ is positive, continuous and bounded on $\R$. It remains to prove that $w(t_0) = w'(t_0) = 0$ implies that $w \equiv 0$.

\begin{proposition}
\label{proposition:w_equiv_0}
Let $q: \R \to (0, \infty)$ be bounded and continuous. Suppose that $w \in C^{2k}(\R)$ is a bounded solution to $\mathcal Pw = q w$ on $\R$ such that for some $t_0 \in \R$
\[ w(t_0) = w'(t_0) = 0. \]
Then $w \equiv 0$ on $\R$. 
\end{proposition}

We give two different proofs according to the number of sign changes of $w$. For further use and clarity, let us define this notion precisely. 

\begin{definition}
[Number of sign changes]
\label{definition:signchanges}
Let $f: \R \to \R$. We define the \emph{number of sign changes} $S(f) \in [0, \infty]$ to be the supremum of all integers $m \geq 0$ such that there exist ordered sequences $-\infty < t_0 < t_1 < ... < t_m < \infty$ of $m+1$ points with $f(t_i) f(t_{i+1}) < 0$ for every $i = 0,1,...,m-1$. 
\end{definition}

\subsection{The case of finitely many sign changes}

In this section, we give the proof of Proposition \ref{proposition:w_equiv_0} under the additional assumption that $w$ has finitely many sign changes on $\R$. In this case we can give a simple proof which is very much analogous to the argument for $k =2$ in \cite{FK} in that only uses iterated comparison for the second-order differential operators into which $\mathcal P$ decomposes. Together with a precise counting of the sign changes of $w$ and its derivatives, the proof can be concluded. A very similar argument can be found in \cite[proof of Lemma 3.8]{OS}. 

A second merit of this argument is that it can be generalized to a certain class of unbounded solutions; see Proposition \ref{proposition:shooting-comparison} below. This version will be relevant in the existence argument in Section \ref{section:shooting} below, where we construct Delaunay solutions using the shooting method.

\begin{proposition}
\label{proposition:finite_sign_changes}
Let $q: \R \to (0, \infty)$ be bounded and continuous. Suppose that $w \in C^{2k}(\R)$ is a bounded solution to $\mathcal Pw = q w$ on $\R$ \emph{which changes sign finitely many times on $\R$} and such that 
\[ w(0) = w'(0) = 0. \]
Then $w \equiv 0$ on $\R$. 
\end{proposition}

\begin{proof}

Define $w_0 = w$ and, inductively, set $w_{j+1} = -w_j'' + a_j^2 w_j$ for $j = 0,...,k-1$, with $a_j$ as in \eqref{P_def}. By definition of $\mathcal P$, we then have $w_k = qw$. We also note that boundedness of $w$ together with the equation $\mathcal P w = qw$ implies boundedness of $w_j$ for all $j=0,...,k-1$ through standard estimates. 

The heart of the proof is the following basic observation: For any $j =0,...,k-1$, if $(a,b)$ with $- \infty < a < b < \infty$ is some positive nodal interval of $w_j$ (that is, $w_j(a) = w_j(b) = 0$ and $w_j > 0$ on $(a,b)$), then there is $c \in (a,b)$ such that $w_{j+1}(c) > 0$. Indeed, it suffices to take $c$ to be the local maximum of $w_j$ on $(a,b)$. 

Similarly, if $(a, \infty)$ is such that $w_j(a) = 0$ and $w_j > 0$ on $(a, \infty)$, then $w_{j+1}(c) > 0$ for some $c$. Indeed, otherwise $w_{j+1}\leq 0$ on $(a, \infty)$, which means $w_j'' \geq a_j^2 w_j > 0$ on $(a, \infty)$. Hence $w_j$ is a strictly convex positive function on the unbounded interval $(a,\infty)$, which contradicts its boundedness. The same goes for intervals of the type $(-\infty, b)$. 

The same argument shows that $w_{j+1}$ takes on a negative value on every negative nodal interval of $w_j$. 

From these observations it follows easily that the number of sign changes of the $w_j$ satisfies 
\begin{equation}
\label{S_inequ}
 S(w_{j+1}) \geq S(w_j) \, \text{ for every } \, j = 0,...,k-1. 
\end{equation}

To find a contradiction, we study more closely the behavior of $w_1 = -w'' + a_0^2 w$ near the origin. If $w \not \equiv 0$, then by ODE uniqueness and Taylor's theorem we have $w(t) \sim c t^m$ near zero, for some $2 \leq m \leq 2k-1$ and some $c \neq 0$. Consequently, $w'' \sim m(m-1)c t^{m-2}$  near zero. It follows that $w_1$ has the \emph{opposite} sign of $w$ near the origin. At the same time, by the observation made before, $w_1$ also takes on the \emph{same} sign as $w$ in its two nodal intervals adjacent to zero. As a consequence $S(w_1) \geq S(w) + 2$. Combining this with \eqref{S_inequ} and recalling $w_k = qw$ with $q > 0$, we find
\[ S(w) = S(qw) = S(w_k) \geq S(w) +2, \]
which is the desired contradiction. Hence $w \equiv 0$. 
\end{proof}

Here is a variant of the above assertion. Recall that $\mathcal P$ and the numbers $a_j$ are defined in \eqref{P_def}. 

\begin{proposition}[Finite sign comparison for the shooting argument]
\label{proposition:shooting-comparison}
Let $q: \R \to (0, \infty)$ be bounded and continuous. Suppose that
$w\in C^{2k}(\mathbb R)$ solves $\mathcal Pw = q w$ on $\R$
and that, for some $d \neq 0$,
\[
  w(t)=d\cosh(a_0 t)+h(t),
  \qquad h,h',\ldots,h^{(2k-2)}\in L^\infty(\mathbb R).
\]
If $w(t_0) = w'(t_0) = 0$ for some $t_0 \in \R$, then $w \equiv 0$ in $\R$.  
\end{proposition}

Finiteness of the number of sign changes is automatic here. Indeed,
$w$ has the sign of $d$ for all sufficiently large $|t|$, and its
zeros are isolated (see Lemma \ref{lemma:isolated-zeros} below). As already mentioned, Proposition \ref{proposition:shooting-comparison} will be needed in the shooting argument in Section \ref{section:shooting}. 
%In the shooting argument, the case $d=0$ is covered by the two-data
%uniqueness theorem for bounded solutions.

\begin{proof}
[Proof of Proposition \ref{proposition:shooting-comparison}]
We argue like in the proof of
Proposition~\ref{proposition:finite_sign_changes}, but we apply the factors of
$\mathcal P$ in a different order. Namely, we set 
$w_0=w$ and put
\[
  w_j=-w_{j-1}''+a_j^2w_{j-1}\quad (1\leq j\leq k-1),
  \qquad w_k=-w_{k-1}''+a_0^2w_{k-1}=qw.
\]
The reason for applying the factor with $a_0$ last is that, for
$1\leq j\leq k-1$, we have
\[
  w_j(t)
  =d\prod_{i=1}^j(a_i^2-a_0^2)\cosh(a_0t)+\mathcal O(1)
  \qquad\text{as }|t|\to\infty .
\]
Indeed, the contribution from $h$ involves only its derivatives
through order $2j\leq2k-2$. Since $a_i>a_0$ for $i\geq1$, each
of $w_0,\ldots,w_{k-1}$ has the sign of $d$ for all sufficiently
large $|t|$. The same holds for $w_k=qw$ because $q>0$.

As in the proof of Proposition \ref{proposition:finite_sign_changes}, we can see that every nodal interval of $w_j$ contains a point
where $w_{j+1}$ has the same sign as $w_j$. On a bounded nodal
interval, the argument is identical to the previous proof.  On an
unbounded nodal interval, take a point sufficiently far out: there, every $w_j$ has the same sign as we just argued.
From here, we can argue as in the proof of Proposition \ref{proposition:finite_sign_changes} to find the contradiction $S(w) \geq S(w) + 2$, unless $w \equiv 0$. 
\end{proof}

\subsection{The general case: possibly infinitely many sign changes}

In this section we give the proof of Proposition \ref{proposition:w_equiv_0} without any additional assumption on the number of sign changes of $w$. 

To start with, we observe that the zeros of $w$ must in any case be isolated.

\begin{lemma}
\label{lemma:isolated-zeros}
Let $I\subset\mathbb R$ be an open interval, let $q\in C(I)$, and
let $w\in C^{2k}(I)$ be a nontrivial solution of $\mathcal P w=qw$.
Then every zero of $w$ has order at most $2k-1$. In particular, the
zeros of $w$ are isolated, and every compact subinterval of $I$
contains only finitely many of them.
\end{lemma}

\begin{proof}
Let $t_0\in I$ be a zero of $w$. If all derivatives of $w$ through
order $2k-1$ vanished at $t_0$, uniqueness for the linear Cauchy
problem would give $w\equiv0$ on $I$. Thus there is a smallest
$r\in\{1,\ldots,2k-1\}$ such that $w^{(r)}(t_0)\ne0$. By Taylor's
formula,
\[
  \lim_{t\to t_0}\frac{w(t)}{(t-t_0)^r}
  =\frac{w^{(r)}(t_0)}{r!}\ne0.
\]
Hence $w$ is nonzero in a punctured neighborhood of $t_0$.
Finally, infinitely many zeros in a compact subinterval would have
an accumulation point there. By continuity this point would itself
be a zero, contradicting its isolation.
\end{proof}

Since the infinitely many sign changes do not allow us to close a sign-count argument as in the proof of Proposition \ref{proposition:finite_sign_changes} above, the argument we give in this case is of a slightly different kind: The idea is to construct a function $g$ which has everywhere the same sign as $w$ and at the same time fulfills 
\begin{equation}
\label{gwq=0}
 \int_{\R} g(t) q(t) w(t) \, dt  = 0. 
\end{equation}
 Since $q > 0$, this forces $w \equiv 0$. 
 
 The identities from Proposition \ref{proposition:green} suggest that $g$ should be built from the fundamental solution $G$: Indeed, by Proposition \ref{proposition:green} we  have $w = G * (qw)$ and thus 
 \begin{equation}
 \label{Gqw}
  w(x) = \int_\R G(t-x) q(t) w(t) \, dt  \quad \text{ and } \quad w'(x) = -\int_\R G'(t - x) q(t) w(t) \, dt. 
\end{equation} 
In particular, at any zero $x_0$ of $w$ we have 
\[ \int_\R G(t-x_0) q(t) w(t) \, dt = 0. \]
By translating $w$ and $q$, to prove Proposition \ref{proposition:w_equiv_0} we may of course assume that $t_0 = 0$. Since $w'(0)=0$, we also have 
\begin{equation}
\label{G'qw}
\int_\R G'(t) q(t) w(t) \, dt = 0. 
\end{equation}  
Therefore any linear combination of the functions $G'$ and $G(\cdot - x)$, with $x$ any zero of $w$, satisfies \eqref{gwq=0}. We shall construct $g$ as a particular linear combination of such functions which has the same sign as $w$, at least on a given interval $[-R,R]$. The positivity of the integrand in \eqref{gwq=0} will then force $w \equiv 0$.

A comparison argument exactly like that used in Proposition \ref{proposition:finite_sign_changes} is still crucially used to control sign changes of functions related by second-order differential operators. Since we are working with the fundamental solution here, a convenient way to formulate this comparison is the following dual form. Recall that the number $S(f)$ of sign changes of a function $f$ has been defined in \ref{definition:signchanges}.

\begin{lemma}[Variation-diminishing property of the fundamental solution]
\label{lem:variation-diminishing}
For $a > 0$, let $g_a(t)=\frac{1}{2a}e^{-a|t|}$. Let $f: \R \to \R$ be bounded and continuous. Then 
\[ S(g_a * f) \leq S(f) \qquad \text{ and } S(G*f) \leq S(f).  \]
\end{lemma}

\begin{proof}
The property for $g_a$ is classical; see e.g. \cite[pp.~98--99, Theorem~1]{Schoenberg1950}. (It is in fact equivalent to the differential form of this property which we used in the proof of Proposition \ref{proposition:finite_sign_changes}, since $g_a$ is precisely the fundamental solution of $-\frac{d^2}{dt^2} + a^2$.) Since $G = g_{a_0} * ... * g_{a_{k-1}}$, the property for $G$ follows. 
\end{proof}

The following two lemmas provide the properties of linear combinations of the fundamental solution which are crucial for our proof.

\begin{lemma}
\label{lemma:gram_green}
Let $G$ be the fundamental solution for $\mathcal P$ as in Proposition \ref{proposition:green}. For $\{x_1,...,x_m\} \subset \R$ with $x_i \neq x_j$ for $i \neq j$, define the matrix $A \in \R^{m \times m}$ by $A_{ij} = G(x_i - x_j)$. 
Then $A$ is invertible. 

In particular, for every $z \in \R^m$, there exists $d \in \R^m$ such that 
\[ \sum_{i=1}^m d_i G(x_j - x_i) = z_j \quad \text{ for every } j = 1,...,m. \]
\end{lemma}

\begin{lemma}
\label{lemma:G_signchanges}
Let $G$ be the fundamental solution for $\mathcal P$ as in Proposition \ref{proposition:green}. Let $\{x_1,...,x_m\} \subset \R$ with $x_i \neq x_j$ for $i \neq j$ and let $d \in \R^m$ be arbitrary.
\begin{enumerate}
[(i)]
\item The linear combination $\sum_{i=1}^m d_i G(t - x_i)$ has at most $m - 1$ sign changes. 
\item The linear combination $G'(t - x_1) + \sum_{i=1}^m d_i G(t - x_i)$ has at most $m$ sign changes. 
\end{enumerate} 
\end{lemma}

(In the terminology of approximation theory, which otherwise we do not use here, Lemma~\ref{lemma:G_signchanges}
says that the translates $G(\cdot-x_1),\ldots,G(\cdot-x_m)$ span a weak Chebyshev space, and that the same holds after adjoining $G'(\cdot-x_1)$. Indeed, these spaces have dimensions $m$ and $m+1$,
respectively, and in each case the lemma bounds the number of sign
changes of any nonzero element by the dimension minus one.
See \cite[Section~2.6, Theorem~2.39]{Schumaker}.)

%%% The following lemma is a bit subtle to prove because such linear combinations need not have isolated zeros. It is more efficient to prove the statement hands-on in the course of the main proof. 
%\begin{lemma}
%\label{lemma:g_signchange}
%Let $\{x_1,...,x_m\} \subset \R$ with $x_i \neq x_j$ for $i \neq j$ and let $d \in \R^m$ be arbitrary. Suppose that $g(t) = G'(t - x_1) + \sum_{i=1}^m d_i G(t - x_i)$ satisfies $g(x_j) = 0$ for all $j = 1,...,m$. 
%
%Then $g$ must change sign at every $x_j$. 
%\end{lemma}

For the proof of Lemma \ref{lemma:gram_green} as well as for further purposes, it is convenient to introduce on $H^k(\R)$ the scalar product 
\begin{equation}
\label{definition_E}
\mathcal E(u,v) := \sum_{j = 0}^k c_j \int_\R  u^{(j)}(t) v^{(j)}(t) \, dt , \qquad \text{ for } u, v \in H^k(\R). 
\end{equation} 
Here, the coefficients $c_j$ are defined by 
\[  \prod_{i=0}^{k-1}(a_i^2+s)=\sum_{j=0}^k c_j s^j, \]
for the $a_i$ as in the definition \eqref{P_def} of the operator $\mathcal P$. 
This definition ensures that whenever $u \in H^{2k}(\R)$, then $\mathcal E(u,v) = \int_{\R} \mathcal P u (t) v(t) \, dt$. Since all the $c_j$ are positive, $\mathcal E$ is indeed a scalar product. 

Writing $G_x(t) := G(t - x)$, as a consequence of $\mathcal P G_x = \delta_x$ and $\mathcal P(-G_x')=-\delta_x'$ we record the following  useful identities.

\begin{lemma}[Evaluation identities for the fundamental solution]
\label{lemma:green_evaluation}
Let $k\geq 2$, let $G$ be the fundamental solution of $\mathcal P$, and write
$G_x(t):=G(t-x)$. Then $G_x,G_x'\in H^k(\R)$ for every $x\in\R$,
and the scalar product $\mathcal E$ defined in \eqref{definition_E}
satisfies
\begin{equation}
\label{E_G_identities}
    \mathcal E(G_x,v)=v(x),
    \qquad
    \mathcal E(-G_x',v)=v'(x)
    \qquad\text{for every }v\in H^k(\R).
\end{equation}
In particular, for all $x,y\in\R$,
\[
    \mathcal E(G_x,G_y)=G(x-y),
    \qquad
    \mathcal E(-G_x',G_y)=G'(x-y).
\]
\end{lemma}

\begin{proof}
We first check that both identities are well defined. By
Proposition~\ref{proposition:green} and its proof, $G$ belongs to
$C^{2k-2}(\R)$ and is a linear combination of $e^{-a_j|t|}$. Thus its weak
derivatives up to order $2k-1$ agree almost everywhere with the
classical derivatives on the two half-lines and belong to $L^2(\R)$.
In particular, $G\in H^{2k-1}(\R)$. Since $k+1\leq 2k-1$, both $G$
and $G'$ belong to $H^k(\R)$, as do their translates.

For $h\in H^k(\R)$ and $\varphi\in C_c^\infty(\R)$, the definition
of weak derivatives and \eqref{definition_E} give
\[
    \langle \mathcal P h,\varphi\rangle
    =\sum_{j=0}^k c_j\int_\R h^{(j)}(t)\varphi^{(j)}(t)\,dt
    =\mathcal E(h,\varphi).
\]
Since $\mathcal P$ commutes with translations and differentiation,
$\mathcal P G_x=\delta_x$ and $\mathcal P(-G_x')=-\delta_x'$.
Applying the preceding identity with $h=G_x$ and $h=-G_x'$ gives
\[
    \mathcal E(G_x,\varphi)=\varphi(x),
    \qquad
    \mathcal E(-G_x',\varphi)
    =-\langle\delta_x',\varphi\rangle=\varphi'(x).
\]
Both sides are continuous in $\varphi$ with respect to the $H^k$ norm.
For the right-hand sides this follows from the one-dimensional Sobolev
embedding, since $k\geq 2$. By density of $C_c^\infty(\R)$ in
$H^k(\R)$, the identities extend to every $v\in H^k(\R)$.
Taking $v=G_y$ gives the last two formulas.
\end{proof}

We can now prove Lemmas \ref{lemma:gram_green} and \ref{lemma:G_signchanges}.

\begin{proof}
[Proof of Lemma \ref{lemma:gram_green}]
For every $i, j$, by Lemma \ref{lemma:green_evaluation} we have $\mathcal E(G_{x_i}, G_{x_j}) = G(x_i - x_j) = A_{ij}$. By bilinearity, it follows that for any $b \in \R^m \setminus \{0\}$
\[ \sum_{i,j} b_i A_{ij} b_j = \mathcal E(h, h)  > 0, \]
where $h = \sum_i b_i G_{x_i}$. Here the strict inequality follows from the fact that $\mathcal E$ is positive definite and the function $h$ is not identically zero (because $\mathcal P h = \sum_i b_i \delta_{x_i}$, a non-trivial sum of linearly independent distributions). It follows that $A$ is strictly positive definite, hence invertible. 
\end{proof}

\begin{proof}
[Proof of Lemma \ref{lemma:G_signchanges}]
Write $g(t) = \sum_{i=1}^m d_i G(t - x_i)$. Fix a standard mollifier $0 \leq \rho \in C^\infty_c(\R)$ supported in $[-1, 1]$ with $\int_\R \rho = 1$ and set $\rho_n(t) = n \rho(nt)$.

Then $g$ is the pointwise limit of $g_n := G * \chi_n$, where $\chi_n(t) = \sum_{i=1}^m d_i \rho_n(t - x_i)$. Since $\chi_n$, for large enough $n$, is a sum of $m$ sign-definite functions with disjoint compact support, its number of sign changes satisfies $S(\chi_n) \leq m-1$ for every $n$ large enough. By the variation-diminishing property of $G$ from Lemma \ref{lem:variation-diminishing}, we have 
\[ S(g_n) = S(G*\chi_n) \leq S(\chi_n) \leq m-1. \]
Finally, the fact that the number of sign changes $S$ is lower-semicontinuous under pointwise convergence is an easy consequence of its definition in \eqref{definition:signchanges}. Hence $S(g) \leq \liminf_{n \to \infty} S(g_n) \leq m-1$. This proves (i). 

To prove (ii), we first obtain from (i) that for every $h > 0$ the function 
\begin{align*}
 g_h(t) &= \frac{G(t + h - x_1) - G(t - x_1)}{h} +  \sum_{i=1}^m d_i G(t - x_i) \\
 &= \frac{1}{h}G(t + h - x_1) + (d_1 - \frac{1}{h}) G(t - x_1) + \sum_{i=2}^m d_i G(t - x_i) 
\end{align*}
has at most $m$ sign changes. Since $G \in C^1$ by Proposition \ref{proposition:green} (note that $k \geq 2$), we have $\frac{G(t + h - x_1) - G(t - x_1)}{h} \to G'(t - x_1)$. Hence again $S(g + G'(\cdot - x_1) \leq m$ by lower semi-continuity.  
\end{proof}

We now have all the tools to prove the main technical result in this section, Proposition \ref{proposition:w_equiv_0}. To do so, we will use Lemmas \ref{lemma:gram_green} and \ref{lemma:G_signchanges} to construct a function $g_R$ satisfying \eqref{gwq=0} and follows the (finitely many) sign changes of $w$ on the interval $[-R, R]$. Letting $R \to \infty$, appropriate uniform estimates on $g_R$ will force $w \equiv 0$.

\begin{proof}
[Proof of Proposition \ref{proposition:w_equiv_0}]
By contradiction, assume that $w \not \equiv 0$. Then the zeros of $w$ are isolated by Lemma \ref{lemma:isolated-zeros}. 

Let us for definiteness and clarity of exposition first make the assumption that $w$ changes sign at $0$. (This holds i particular when $w$ is odd, for instance in the important case $w(t) = v(t_0 +t ) - v(t_0 - t)$ of Corollary \ref{corollary:reflection_symmetry}.) Moreover, after possibly replacing $w(t)$ by $w(-t)$ (and $q$ by $q(-t)$) we may also assume that $w > 0$ in a right neighborhood $(0, \delta)$ of $0$.   We will explain at the end of the proof how to modify the argument in case $w$ does not change sign at $0$. 

\textit{Step 1. Construct a test function $g_R$ for sign changes on $[-R, R]$. } We fix $R > 0$ and let $X_R$ be the set of zeros of $w$ in $[-R, R]$ where $w$ changes sign. By Lemma \ref{lemma:isolated-zeros}, $X_R$ is a finite set, and by assumption $0 \in X_R$. Let $m$ be the cardinality of $X_R$ and $x_1, ..., x_m$ be its distinct elements. 

By Lemma \ref{lemma:gram_green}, there exist a unique pair $(\alpha,b)$ with $\alpha \in \R^m$ and $b \in \R$ such that 
 \begin{equation}
 \label{gR_explicit}
 g_R(t) := - b G'(t) + \sum_{i=1}^m \alpha_i G(t - x_i) 
\end{equation}  
 satisfies 
 \begin{equation}
 \label{gR_properties}
 g_R(x_j)=0 \quad \text{ for all } j = 1,...,m, \quad \text{ and } g_R'(0) = 1. 
\end{equation}  
Indeed, Lemma \ref{lemma:gram_green} guarantees that there is $ d\in \R^m$ such that 
\[  \sum_{i=1}^m d_i G(x_j - x_i) = G'(x_j) \quad \text{ for all } j = 1,...,m. \]
Thus $h(t) := -G'(t) + \sum_{i=1}^m d_i G(t - x_i)$ vanishes in every point of $X_R$. By \eqref{E_G_identities}, this implies 
\[ \mathcal E(h,h) = h'(0) + \sum_{i=1}^m d_i h(x_i) = h'(0). \]
Since $h$ does not vanish identically ($\mathcal P h$ is a sum of linearly independent distributions) and $\mathcal E$ is positive definite, we conclude that $h'(0) = \mathcal E(h,h) \neq 0$. Thus, $g_R := \frac{h(t)}{h'(0)}$ has all the desired properties \eqref{gR_properties}. As already discussed above, as a consequence of \eqref{Gqw} and \eqref{G'qw}, the function $g_R$ fulfills 
\begin{equation}
\label{gqw_proof}
\int_\R g_R(t) q(t) w(t) \, d t = 0
\end{equation}
for every $R > 0$. 

\textit{Step 2. The sign of $g_R$. } 

In this step we will show that the sign of $g_R$ necessarily follows the sign of $w$ on $[-R, R]$, that is, 
\begin{equation}
\label{gRw_contrad}
g_R(t) w(t) \geq 0 \qquad \text{ for all } t \in [-R, R]. 
\end{equation}
(In the terminology of approximation theory, this is an instance of the fact that in a weak Chebyshev
space of dimension $m+1$ one can find a nonzero function with prescribed alternating weak signs on the intervals separated by any $m$ given points; see \cite[Definition~1.1 and Lemma~2.2]{DNS}. The proof of \eqref{gRw_contrad} we give below is self-contained.)

By contradiction, if \eqref{gRw_contrad} is not true, then there is $t \in [-R, R]$ such that 
\begin{equation}
\label{gRtwt}
g_R(t) w(t) < 0.
\end{equation}  
On the other hand, recalling that $w > 0$ on some small interval $(0, \delta)$ as well as $g_R(0) = 0$ and $g_R'(0) = 1$, we can find $s \in (0, \delta)$ such that 
\begin{equation}
\label{gRsws}
g_R(s) > 0 \, \text{ and } \, w(s) > 0,\, \text{ in particular } \, g_R(s) w(s) > 0.
\end{equation}  
Clearly, neither $s$ nor $t$ are in $X_R$. We may suppose without loss that $t$ is to the right of $s$ and that precisely $N$ points of $X_R$ are between $s$ and $t$.

We claim that in this case we can choose $\eps > 0$ and $z \in \text{span}\{G', G_{x_1}, ..., G_{x_m} \} =: V_{X_R}$ such that $g_R + \eps z$ has (strictly) alternating signs along the ordered list of $m + 2$ points 
\[ x_1 < ... < x_{l-1} = 0 < s < x_{l} < ... < x_{l+N-1} < t < ... < x_m. \]
That is, $g_R + \eps z$ has at least $m +1$ sign changes. Since $g_R + \eps z$ is itself in $V_{X_R}$, this contradicts Lemma \ref{lemma:G_signchanges}. 

It thus remains to construct an appropriate choice of $\eps$ and $z$. We will construct 
\begin{equation}
\label{z_eta}
z = \sum_{i=1}^m d_i G_{x_i} \quad \text{ with } z(x_j) = \eta_j \in \{-1, +1 \}. 
\end{equation} 
By Lemma \ref{lemma:gram_green}, for every possible distribution of the signs $\eta_j \in \{ \pm 1\}$ there exists $d \in \R^m$ such that the corresponding $z$ satisfies \eqref{z_eta}. Since $g_R$ vanishes in all the $x_j$, the sign of $(g_R+ \eps z)(x_j)$ is simply that of $\eta_j$. Moreover, for small enough $\eps$, the signs of  $g_R+ \eps z$ at $s$ and $t$ are simply those of $g_R$. 

We start by assigning $\eta_j = (-1)^{j-l+1}$ to be the sign of $z$ at $x_j$ for  $j = l,...,l+N-1$, that is, for the points $x_j$ lying between $s$ and $t$.

The crucial point to check now is that $g_R(t)$ must have the opposite sign of $\eta_{l+N-1}$, that is, the sign alternation can persist across $t$. Indeed, since $w$ changes sign $N$ times between $s$ and $t$, we have $\text{sign}(w(t)) = (-1)^N$. Together with \eqref{gRsws} and \eqref{gRtwt} it follows that $\text{sign}(g_R(t)) = (-1)^{N+1}$. This is precisely the opposite sign with respect to $\eta_{l+N-1} = (-1)^N$ assigned earlier.  The following diagram illustrates the construction in the simple case $N =1$. (In case $N=0$ the relation $\text{sign}(g_R(t)) = -\text{sign}(g_R(s))$ follows directly from \eqref{gRtwt} and \eqref{gRsws}.)

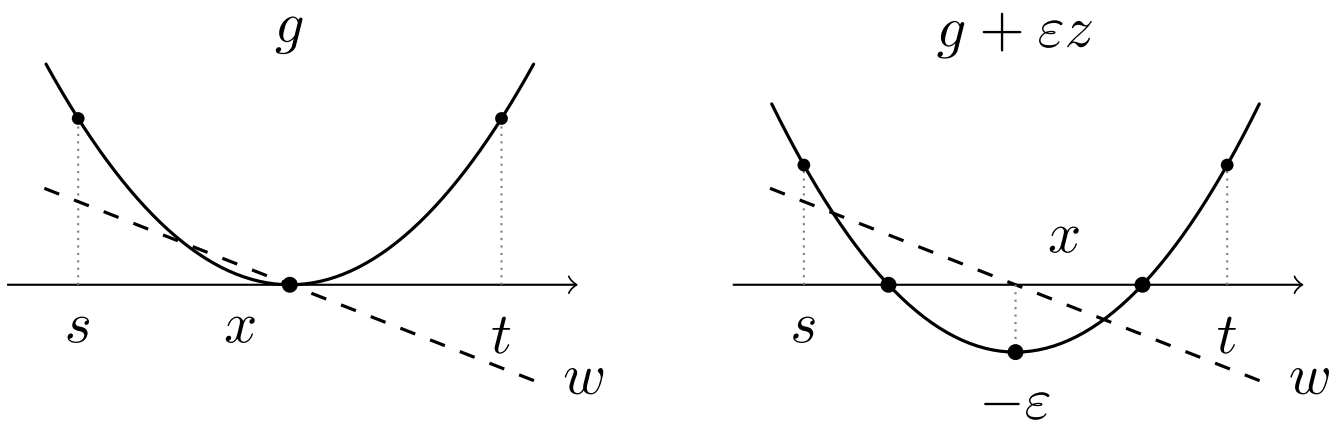
\begin{figure}[htbp]
  \centering
  \begin{tikzpicture}[
    x=1.12cm, y=1.10cm, font=\small,
    axis/.style={->,thin},
    guide/.style={densely dotted,gray},
    graph g/.style={semithick,line cap=round},
    graph w/.style={semithick,dashed}
  ]

    \foreach \offset/\coef/\depth/\heading in {
      0/0.64/0/{g},
      4.8/0.72/0.405/{g+\varepsilon z}
    }{
      \begin{scope}[xshift=\offset cm]
        \node at (0,1.50) {$\heading$};
        \draw[axis] (-1.67,0) -- (1.70,0);

        % The values at s and t stay positive in both panels.
        \foreach \u/\lab in {-1.25/s,1.25/t} {
          \draw[guide] (\u,0) -- (\u,{\coef*\u*\u-\depth});
          \node[below=2pt] at (\u,0) {$\lab$};
          \fill (\u,{\coef*\u*\u-\depth}) circle (1.2pt);
        }

        % The same w in both panels: w(s)>0, w(x)=0, w(t)<0.
        \draw[graph w] (-1.45,0.58) -- (1.45,-0.58)
          node[right=1pt] {$w$};

        % Solid curve: g on the left, g + epsilon z on the right.
        \draw[graph g,domain=-1.44:1.44,samples=65]
          plot (\x,{\coef*\x*\x-\depth});

        \ifdim\depth pt=0pt
          % Both curves vanish at x, but only w changes sign.
          \fill (0,0) circle (1.5pt);
          \node[below left=2pt] at (0,0) {$x$};
        \else
          % At x the perturbed curve has value -epsilon.
          \draw[guide] (0,0) -- (0,-\depth);
          \node[above right=2pt] at (0,0) {$x$};
          \fill (0,-\depth) circle (1.5pt)
            node[below=2pt] {$-\varepsilon$};

          % The two new zeros of the solid curve.
          \fill (-0.75,0) circle (1.5pt);
          \fill ( 0.75,0) circle (1.5pt);
        \fi
      \end{scope}
    }
  \end{tikzpicture}

  \caption{Changing $g$ to $g + \eps z$ produces alternating signs at $s < x < t$.  }
  \label{fig:touching-zero-perturbation}
\end{figure}

We can now simply complete the choice of $\eta_j$ by  assigning alternating signs to the left of $s$ and to the right of $t$, with no further obstructions. As explained above, as a consequence of sign-alternation the resulting function $g_R + \eps z$ has at least $m+1$ sign-changes, contradicting Lemma \ref{lemma:G_signchanges}. Hence \eqref{gRtwt} cannot occur, and we have proved \eqref{gRw_contrad}.

\textit{Step 3. Letting $R \to \infty$. } 

By \eqref{gqw_proof}, the function $g_R$ constructed above satisfies $\int_\R g_R qw = 0$ for every $R> 0$. On the other hand, by \eqref{gRw_contrad} we only know that the integrand $g_R qw$ is non-negative in $[-R,R]$. To complete the desired contradiction, we thus need to show that 
\begin{equation}
\label{tails}
\int_{\R \setminus [-R, R]} g_R q w \, dt \to 0 \qquad \text{ as } R \to \infty
\end{equation}  
and that there is $c > 0$ such that 
\begin{equation}
\label{unif_positive}
\int_{-R}^R g_R qw \, dt \geq c > 0
\end{equation} 
uniformly for all $R$ large enough. Indeed, from \eqref{tails} and \eqref{unif_positive} it follows at once that 
\[ 0 = \int_\R g_R q w \, dt = \int_{-R}^R g_R qw \, dt + \int_{\R \setminus [-R, R]} g_R q w \, dt \geq \frac{c}{2} > 0 \]
for $R$ large enough, a contradiction. 

For the proof of both \eqref{tails} and \eqref{unif_positive}  the following observation is useful: Among all
$u\in H^k(\R)$ satisfying
\begin{equation}
\label{var_cond}
  u(x)=0\quad \text{ for } x\in X_R  \, \text{ and } \, u'(0)=1,
  \end{equation}

the function $g_R$ has the least energy $\mathcal E(u,u)$. Indeed,
$u-g_R$ vanishes at all points of $X_R$ and has derivative zero at the
origin. By Lemma \ref{lemma:green_evaluation} and the explicit expression of $g_R$ from \eqref{gR_explicit}, it follows that we have $\mathcal E(g_R,u-g_R)=0$. This gives 
\begin{equation}
\label{gR_minimal}
\mathcal E(u,u)
  =\mathcal E(g_R,g_R)+\mathcal E(u-g_R,u-g_R) \geq \mathcal E(g_R, g_R).
\end{equation}

To prove \eqref{unif_positive}, now choose $\phi\in C_c^\infty(\R)$ equal to $t$ near zero and supported
in an interval containing no other zero of $w$. Then $\phi$ satisfies \eqref{var_cond} for every $R$, so that by \eqref{gR_minimal} we have
\begin{equation}
\label{EgR_bound}
\mathcal E(g_R,g_R)\leq\mathcal E(\phi,\phi). 
\end{equation}
Since $k\geq2$, this shows $\|g_R''\|_2 \leq C < \infty$, independently of $R$. By the fundamental theorem of calculus together with Cauchy-Schwarz, we thus have  
\[
 |g_R'(t)-1| = |g_R'(t)-g_R'(0)| \leq \int_0^t |g_R''(s)| \, ds \leq  \sqrt{t}\,\|g_R''\|_2 \leq C \sqrt{t} \text{ for all } t> 0.
\]
Hence for $\rho > 0$ small enough we have $g_R(t)\geq t/2$.
Taking $\rho$ small enough that $w>0$ on $(0,\rho]$, we conclude from \eqref{gRw_contrad} that, for every $R \geq \rho$,
\begin{equation}\label{gR_positive_mass}
  \int_{-R}^R qwg_R
  \geq \frac12\int_0^\rho t q(t)w(t)\,dt =: c >0.
\end{equation}
This proves \eqref{unif_positive}. 

To prove \eqref{tails}, we write
\[
  T_R(j):=\sum_{i=0}^k c_i\int_{|t|>j}|g_R^{(i)}(t)|^2\,dt .
\]
For each integer $j\geq1$, we choose a smooth cutoff $\chi_j$ equal
to one on $[-j,j]$ and zero outside $[-j-1,j+1]$, with derivatives
up to order $k$ bounded independently of $j$. The function
$\chi_j g_R$ again satisfies \eqref{var_cond}. By \eqref{gR_minimal}, we find $\mathcal E(g_R, g_R) \leq \mathcal E(\chi_j g_R, \chi_j g_R)$. Since $\chi_j \equiv 1$ on $[-j,j]$, the integrals over $[-j, j]$ cancel and we get
\[
  T_R(j)
  \leq \sum_{i=0}^k c_i
       \int_{j<|t|<j+1}|(\chi_jg_R)^{(i)}|^2\,dt
  \leq C\bigl(T_R(j)-T_R(j+1)\bigr).
\]
The last inequality follows from the product rule, with $C>1$
independent of $j$ and $R$. Hence $T_R(j+1) \leq \theta T_R(j)$ with $\theta = \frac{C-1}{C} < 1$. Since also $T_R(1)$ is bounded uniformly in $R$ by \eqref{EgR_bound}, we find
\[
  T_R(j)^{1/2}\leq C e^{-\gamma j}
\]
for some $\gamma>0$ independent of $R$. By Cauchy--Schwarz, the same bound holds for $\int_{j<|t|<j+1}|g_R(t)|\,dt$.

Since $qw$ is bounded, summing over $j\geq R$, with $R$ a positive integer, gives $\int_{|t|>R}|qwg_R|\to0$. This proves \eqref{tails}. Hence the proof of Proposition \ref{proposition:w_equiv_0} is complete, in case $w$ changes sign at zero.

\textit{Step 4. The case when $w$ does not change sign at zero. }
Let us briefly describe how the above needs to be modified in case that $w$ does not change sign at zero.
After replacing $w$ by $-w$ if necessary, we may assume that $w$ is
positive on both sides of zero near the origin. We now have
$0\notin X_R$. Accordingly, we can normalize the value of $g_R(0)$ to equal $1$ instead of normalizing the derivative $g_R'(0)$. That is, we consider the unique (again by Lemma \ref{lemma:gram_green}) $g_R$ satisfying
\[
  g_R=bG+\sum_{x\in X_R}c_xG_x,\quad \text{ with } 
  g_R(0)=1 \, \text{ and } \, g_R(x)=0 \, \text{ for all } x\in X_R.
\]
Since $w(0)=0$, the identity
$\int_\R qwg_R=0$ follows from \eqref{Gqw}. The span $V_{X_R}$ now consists
of $m+1$ ordinary translates $G_{x_j}$ and does not contain $G'$. In this case, Lemma~\ref{lemma:G_signchanges}(i)
gives the same bound of $m$ sign changes. Choosing $s>0$ close to
zero, we again have $g_R(s),w(s)>0$, and the rest of Step~2 applies verbatim.

In Step~3 the observation is accordingly that $g_R$ minimizes $\mathcal E$ among functions satisfying $u(0)=1$ and $u|_{X_R}=0$ (instead of $u'(0) = 1$ and
$u|_{X_R}=0$). We take $\phi$ equal to one near zero. The resulting
uniform energy bound gives
$|g_R(t)-1|\leq\sqrt{t}\,\|g_R'\|_2$ for $t\geq0$,
so $g_R\geq1/2$ on a fixed interval $[0,\rho]$. The lower bound
in \eqref{gR_positive_mass} becomes $\frac12\int_0^\rho qw>0$.
The cutoff $\chi_jg_R$ still has all the prescribed values, so the same tail estimate completes the proof.
\end{proof}

\begin{remark}
\label{remark_subexp}
The proof we gave shows that Proposition~\ref{proposition:w_equiv_0} remains valid if the  boundedness hypothesis
on $w$ is replaced by the assumption that for every $\delta > 0$ there is $C  < \infty$ such that
$|w(t)|\leq C e^{\delta|t|}$. 
Indeed, Proposition~\ref{proposition:green}(ii) still gives
\eqref{Gqw} in this case. In the last step of the proof, choose $0<\delta<\gamma$.
The integral of $|qwg_R|$ on $\{j<|t|<j+1\}$ is then bounded by
$C e^{\delta(j+1)-\gamma j}$, which is summable in $j$.
\end{remark}

\section{Existence via shooting}
\label{section:shooting}

In this section we complement the uniqueness results from the previous section by the following existence result, which we invoked in the proof of our main result Theorem \ref{thm:delaunay}. 

\begin{theorem}
\label{theorem:shooting}
Let $\eps_0$ be defined by \eqref{eps_0_def} and $\mathcal P$ by \eqref{P_def}. For every $\eps \in (0, \eps_0)$, there exists a positive periodic solution $v \in C^{2k}(\R)$ to the equation $\mathcal P v = v^p$ with $v(0) = \eps = \min v$ and $v'(0) = 0$. Every such solution satisfies $|v'| < \frac{n-2k}{2} v$. 
\end{theorem}

Similarly to \cite[Section 3]{FK}, we prove Theorem \ref{theorem:shooting} by a shooting argument. That is, we are going to find the desired solution of $\mathcal Pv = v^p$ as the solution $v = v_b$  of an initial value problem with data 
\begin{equation}
\label{shooting_ivp_b}
v(0) = \eps,  \quad v^{(2i)}(0)= b_i  \text{ for some } b \in \R^{k-1}, \quad \text{ and } v^{(2j+ 1)} (0) = 0 \text{ for all } j = 0,...,k-1. 
\end{equation} 

We will use a topological argument to prove that there exists a set of initial values $b \in \R^{k-1}$ such that $v_b$ is the periodic solution we are looking for. Since we have already proved independently that every bounded solution with $v(0) = \eps$ and $v'(0) = 0$ is periodic, the key property to look for is boundedness. 

We argue in two steps. The first step is the following proposition. Here we carry out the topological argument of the shooting method to solve an auxiliary problem. 

Recall that $a_0 = \frac{n-2k}{2}$ as defined in \eqref{P_def}. 

\begin{proposition}
\label{proposition:shooting}
Let $f\in C^1(\mathbb R)$ be bounded and globally Lipschitz.
For every $\eps \in\mathbb R$, there exists an even solution
$v\in C^{2k}(\mathbb R)$ of $\mathcal P v=f(v)$ with $v(0)=\eps$
of the form
\[
  v(t)=d\cosh(a_0t)+h(t),
\]
where $d\in\mathbb R$ and $h^{(j)}\in L^\infty(\mathbb R)$
for $0\le j\le 2k-2$.
\end{proposition}

One can remark that our initially desired setting is being relaxed in two ways in the statement of Proposition \ref{proposition:shooting}. Both are connected to technical questions arising in the shooting proof. 

Firstly, the nonlinearity is a bounded, globally Lipschitz function instead of $s \mapsto s^p$. This ensures that for \emph{every} $b \in \R^{k-1}$ the solution $v_b$ to $\mathcal Pv = f(v)$ with initial values \eqref{shooting_ivp_b} is globally defined. 

Secondly, the solution $v$ constructed by the topological shooting argument of Proposition \ref{proposition:shooting} need not be bounded, but is allowed to have a (precisely defined) unbounded component $d \cosh(a_0 t)$. The reason for this is that allowing this additional degree of freedom will enable us to adjust one of the target conditions in the proof of Proposition \ref{proposition:shooting} below. As a result, we will have the same number of conditions as degrees of freedom $b \in \R^{k-1}$ and we are in a position to apply Brouwer's fixed point theorem to conclude. 

\begin{proof}
[Proof of Proposition \ref{proposition:shooting}]
Let $\eps \in \R$ be fixed. For every $b \in \R^{k-1}$, consider the unique solution $v_b \in C^{2k}(\R)$ solving  $\mathcal P v_b = f(v_b)$ with initial values \eqref{shooting_ivp_b}. Since $t \mapsto v_b(-t)$ has the same initial values, $v_b$ is even by initial-value uniqueness. 

Let $h_b := G*f(v_b)$. By Proposition \ref{proposition:green}, we have $\mathcal P h_b= f(v_b)$, and $h_b$ is even because $G$ and $v_b$ are. Moreover, still by Proposition \ref{proposition:green} we have 
\begin{equation}
\label{h_bound}
\|h^{(i)}_b \|_\infty \leq \|G^{(i)}\|_1 \|f\|_\infty < \infty \qquad \text{ for all } i = 0,...,2k-2. 
\end{equation}

Let 
\begin{equation}
\label{tilde-h}
 \tilde{h}_b(t) := h_b(t) + (\eps - h_b(0)) \cosh(a_0 t).
\end{equation}
Then $\tilde{h}_b(0) = \eps$ and $\mathcal P \tilde{h}_b = f(v_b)$ because $\mathcal P \cosh(a_0 \cdot) = 0$. 

Define the map $S: \R^{k-1} \to \R^{k-1}$ by 
\[ S_i(b) = \tilde{h}_b^{(2i)}(0). \]
The proof of the proposition now reduces to showing that $S$ has a fixed point. Indeed, if $S(b) = b$, then $\tilde{h}_b$ and $v_b$ share the same $2k$ initial values and solve the same equation with right hand side $f(v_b)$. Thus $v_b = \tilde{h}_b$. This function solves $\mathcal P(v_b) = f(v_b)$ and has the claimed properties by \eqref{h_bound} and \eqref{tilde-h}, if we set $d = \eps - h_b(0)$. 

To find the desired fixed point $b$ of $S$, we invoke Brouwer's fixed point theorem, which states that every continuous map of a closed ball into itself has a fixed point, see e.g. \cite[Chapter 2, Section 2, Theorem 4]{AubinEkeland}. Let us check that $S$ satisfies the hypotheses of Brouwer's theorem. 

Firstly $S$ is continuous: if $b_m \to b$, then $v_{b_m}^{(j)} \to v_b^{(j)}$ locally uniformly for all $j= 0,...,2k-1$ by continuous dependence on the initial values. Thus $f(v_{b_m}) \to f(v_b)$. Now $h_{b_m}^{(2i)}(0) \to h_b^{(2i)}(0)$ follows for every $i = 0,...,k-1$ by dominated convergence with majorant $|G^{(2i)}(-t) | \|f\|_\infty$. Thus $S(b_m) \to S(b)$. 

On the other hand, from \eqref{tilde-h} we see that $S_i(b) = \tilde{h}^{(2i)}(0) = h_b^{(2i)}(0) + (\eps - h_b(0)) a_0^{2i}$ for every $i=1,...,k-1$. By \eqref{h_bound}, $S(b)$ is therefore bounded independently of $b$. 

As a consequence, $S$ defines a continuous map from a large enough closed ball about the origin into itself. An application of Brouwer's fixed point theorem now finishes the proof as explained above. 
\end{proof}

To complete the proof of Theorem \ref{theorem:shooting}, it now remains to remove the two relaxations introduced in Proposition \ref{proposition:shooting}. Namely, we need to show that $d = 0$ and that $v$ solves the ODE with $v^p$ instead of $f(v)$ as the right side. 

\begin{proof}
[Proof of Theorem \ref{theorem:shooting}]
Recall the spherical solution $V(t) = A \cosh(t)^{-a_0}$ defined in \eqref{spherical_solution} with $\max V = A$. 
Let $f \in C^1(\R)$ be any bounded, globally Lipschitz function with $f(s) = s^p$ for $s \in [0, A]$, $f \equiv 0$ on $(-\infty, 0)$ and $f' > 0$ on $(0, \infty)$. Clearly, we then have $\mathcal P V_\tau = f(V_\tau)$ for every translate $V_\tau = V( \cdot + \tau)$ with $\tau \in \R$. 

Let $v(t) = h(t) + d \cosh(a_0 t)$ be the solution to $\mathcal P v = f(v)$ constructed in Proposition \ref{proposition:shooting}.

The set of points $\{ (V(t), V'(t)) \, : \, t \in \R \}$ bounds an open set $\mathcal D$ in the two-dimensional phase plane, which is depicted in the following figure. 

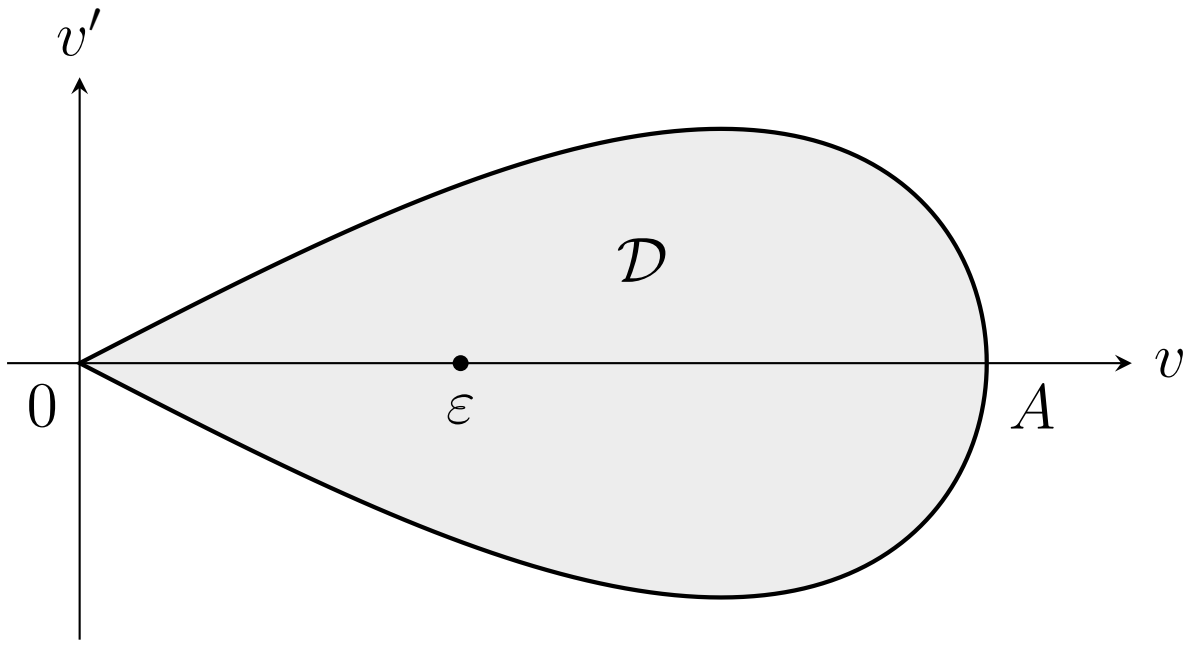
\begin{figure}[htbp]
  \centering
  \begin{tikzpicture}[x=6cm,y=1.55cm,>=stealth]
    \def\aval{1}       % a = (n-2k)/2
    \def\neck{0.42}    % ratio epsilon/A

    % Scale the axes so that A is one horizontal unit and
    % the maximum of |V'| is one vertical unit.
    \pgfmathsetmacro{\ypeak}{(\aval/(\aval+1))^(\aval/2)/sqrt(\aval+1)}
    \tikzset{declare function={rho(\t)=pow(max(0,sin(\t)),\aval);}}

    \filldraw[fill=black!7,draw=black,thick]
      plot[domain=0:180,samples=181,variable=\t]
        ({rho(\t)},{rho(\t)*cos(\t)/\ypeak}) -- cycle;

    \draw[->] (-0.08,0) -- (1.16,0) node[right] {$v$};
    \draw[->] (0,-1.18) -- (0,1.22) node[above] {$v'$};

    \node[below left]  at (0,0) {$0$};
    \node[below right] at (1,0) {$A$};
    \node at (0.62,0.44) {$\mathcal D$};
    \fill (\neck,0) circle[radius=1.5pt]
      node[below=2pt] {$\varepsilon$};
  \end{tikzpicture}
  \caption{The region $\mathcal D$ in the $(v,v')$-plane.
    The spherical trajectory $(V,V')$ traces its boundary except
    for the origin, which it approaches as $t\to\pm\infty$.
    }
  \label{fig:shooting-region}
\end{figure}
Notice that the initial value $(\eps, 0)$ of $v$ lies inside $\mathcal D$. We shall show that 
\begin{equation}
\label{claim_D}
(v(t), v'(t)) \in \mathcal D \quad \text{ for all } t \in \R. 
\end{equation}
Suppose thus that \eqref{claim_D} is not true. Then there is a first time $t_* > 0$ such that $(v(t_*), v'(t_*)) \in \partial \mathcal D$. It follows that  $v(t_*) > \eps e^{-a_0 t_*} > 0$; in particular, $v(t_*) \neq 0$. Therefore there is $t \in \R$ such that $(v(t_*), v'(t_*)) = (V(t), V'(t))$. Letting $\tau = t - t_*$, we thus have that $w = v - V_\tau$ satisfies 
\begin{equation}
\mathcal Pw = qw \quad \text{  with } \, q(t)=\int_0^1 f'\bigl((1-s)V_\tau(t)+sv(t)\bigr)\,ds > 0
\end{equation} 
and
\begin{equation}
\label{wt*}
w(t_*) = w'(t_*) = 0. 
\end{equation} 
If $d \neq 0$, we can apply Proposition \ref{proposition:shooting-comparison}. (Note that the hypotheses of Proposition \ref{proposition:shooting-comparison} are indeed fulfilled because both $h$ and $V_\tau$ are bounded with bounded derivatives.) We conclude that $w \equiv 0$, which is a contradiction because $d \cosh(a_0 \cdot)$ is unbounded, while $h$ and $V_\tau$ are bounded. 

If $d = 0$, $w$ is bounded. In this case we can apply Proposition \ref{proposition:w_equiv_0} to conclude again from \eqref{wt*} that $w \equiv 0$. As above, this is impossible because $(v(0), v'(0)) = (\eps, 0) \in \mathcal D$. This completes the contradiction argument and hence the proof of \eqref{claim_D}.

Now that \eqref{claim_D} is established, it follows that $v$ only takes values in $[0, A]$ and hence $\mathcal Pv = v^p$ on all of $\R$. Moreover, $|v'| < a_0 v$ holds on all of $\R$. By the classification part of Theorem \ref{thm:delaunay} already established it follows that $v$ must be a periodic solution. Indeed, the radial function $u(x) = |x|^{-\frac{n-2k}{2}} v(\ln |x|)$ on $\R^n \setminus \{0\}$ cannot have a removable singularity, because otherwise  it would have to be a scaled Aubin-Talenti bubble centered in $0$ by \cite{WX}, in which case $v = V_\tau$ for some $\tau  \in \R$. But this is impossible because $(v(0), v'(0)) = (\eps, 0) \in \mathcal D$, while by definition $(V_\tau(t), V_\tau'(t)) \in \partial \mathcal D$ for every $t, \tau \in \R$.  Hence $u$ must have a non-removable singularity. We have proved in Section \ref{section:uniqueness} that this implies $v \equiv \eps_0$ or $v$ is periodic with one local maximum and one local minimum per fundamental period. Since $v(0) = \eps < \eps_0$, the second alternative must hold. Moreover, recalling Lemma \ref{lemma:max-min}, we see that the critical value $\eps < \eps_0$ must in fact be the minimum of $v$. 
\end{proof}

\section{Nondegeneracy}
\label{section:nondeg}

In this section we prove Theorem \ref{thm:nondegeneracy}. We prove each of the assertions (i), (ii) and (iii) in a separate subsection.  

The following simple consequence of the comparison statement in Proposition \ref{proposition:w_equiv_0} will be useful in the following. 

\begin{lemma}
\label{lemma:nondegenerate_minimum}
For every $\eps\in(0,\eps_0)$, let $v_\eps$ be the Delaunay-type solution from Theorem \ref{thm:delaunay}. Then $v_\eps''(0)>0$.
\end{lemma}

\begin{proof}
Since $v_\eps$ has a minimum at zero, we have $v_\eps'(0)=0$ and
$v_\eps''(0)\geq0$. Set $w=v_\eps'$. Differentiating
$\mathcal P v_\eps=v_\eps^p$, we see that $w$ is a bounded periodic
solution of
\[
    \mathcal P w=pv_\eps^{p-1}w \qquad\text{on }\R.
\]
If $v_\eps''(0)=0$, then $w(0)=w'(0)=0$. Since $pv_\eps^{p-1}$
is positive and bounded, Proposition~\ref{proposition:w_equiv_0}
gives $w\equiv0$. This contradicts the fact that $v_\eps$ is
nonconstant for $\eps\in(0,\eps_0)$.
\end{proof}

\subsection{Differentiability of $v_\eps$ and $T_\eps$}

In this subsection we prove that the Delaunay solutions $v_\eps$ and their minimal period $T_\eps$ depend on $\eps$ in a differentiable way.

\begin{proposition}
\label{proposition:differentiable}
Let $v_\eps$ and $T_\eps$ be as in Theorem \ref{thm:delaunay}. Then the maps $\eps\mapsto v_\eps$ (viewed as a map into $C^{2k}_{\mathrm{loc}}(\R)$) and $\eps \mapsto T_\eps$ are continuously differentiable on
$(0,\eps_0)$. 
\end{proposition}

This is precisely assertion (i) of Theorem \ref{thm:nondegeneracy}. 

When $k=1$, the smoothness of $\eps \mapsto v_\eps$ follows directly from smooth dependence on the initial data $(\eps, 0)$. The smoothness of $\eps \mapsto T_\eps$ follows by the implicit function theorem applied to the function $F(\eta, t)= v_\eta'(t)$, which has a zero at $(\eps, T_\eps)$ and whose $t$-derivative in $(\eps, T_\eps)$, 
\[ \partial_t F(\eps, T_\eps) = v_\eps''(T_\eps) = v''_\eps(0) = v_\eps(0) (B - v_\eps^{p-1}) = \eps (\eps_0^{p-1} - \eps^{p-1}) > 0 \]
is non-zero because $\eps \in (0, \eps_0)$; see, e.g., \cite{MPU, MP} for these and other properties in case $k =1$. The proof of Proposition \ref{proposition:differentiable} we give below is a variant of this argument which takes into account the larger number of initial conditions for a $2k$-th order ODE. For $k=2$, a very similar argument, which in particular uses a comparison principle analogous to our Proposition \ref{proposition:w_equiv_0}, is performed in \cite[proof of Theorem 3]{vdB}.

\begin{proof}[Proof of Proposition \ref{proposition:differentiable}]
Fix $\eps\in(0,\eps_0)$ and write $v=v_\eps$ and $S=T_\eps/2$. We will obtain the smooth dependence of both $v$ and $T$ on $\eps$ by an application of the implicit function theorem to a suitable auxiliary function $F$. 
%We use the symmetry of $v$ about $0$ and $S$ to determine its even initial data and its half-period simultaneously.

For $\eta$ near $\eps$ and $b=(b_1,\ldots,b_{k-1})\in\R^{k-1}$,
let $y(\cdot;\eta,b)$ solve $\mathcal Py=y^p$ with initial data
\[
    y(0)=\eta, \qquad y^{(2j)}(0)=b_j \quad \text{for } 1\leq j\leq k-1,
    \qquad y^{(2j+1)}(0)=0 \quad \text{for } 0\leq j\leq k-1.
\]
Set $b_*=(v''(0),\ldots,v^{(2k-2)}(0))$. Since
$y(\cdot;\eps,b_*)=v$ is positive, for $(\eta,b)$ near $(\eps,b_*)$
the solutions exist and remain positive on a fixed interval containing
$[0,S]$ in its interior. By smooth dependence on the initial data,
the map
\[
    F(\eta,b,s)
    :=\bigl(y^{(2j+1)}(s;\eta,b)\bigr)_{j=0}^{k-1}
    \in\R^k
\]
is continuously differentiable near $(\eps,b_*,S)$. By symmetry of $v$
about $S$, we have $F(\eps,b_*,S)=0$.

We claim that the derivative of $F$ with respect to $(b,s)$ is
invertible at $(\eps,b_*,S)$. Indeed, let $(\beta,\sigma)$ belong to its
kernel; it suffices to show that $(\beta, \sigma) = (0,0)$. We set
\[
    w(t)=\left.\frac{d}{dh}y(t;\eps,b_*+h\beta)\right|_{h=0}.
\]
Then $w$ extends to an even solution of $\mathcal Pw=pv^{p-1}w$
on $\R$. Moreover, since the zero- and first-order initial values of $y(t;\eps,b_*+h\beta)$ are independent of $h$, we have $w(0)=w'(0)=0$. 

To apply Proposition \ref{proposition:w_equiv_0}, by Remark \ref{remark_subexp}, we need to show that $w$ grows subexponentially. Since $(\beta, \sigma)$ is in the kernel of $\partial_{(b,s)} F(\eps, b_*,S)$, we have that  
\[
0 = \left.\frac{d}{dh}y^{(2j+1)}(S + h \sigma;\eps,b_*+h\beta)\right|_{h=0}  = w^{(2j+1)}(S)+\sigma v^{(2j+2)}(S) 
\]
for all $j = 0,...,k-1$. 
That is, all odd derivatives up to order $2k-1$ of $w+\sigma v'$
vanish at $S$. Since $w+\sigma v'$ solves the linearized equation
and its coefficient $pv^{p-1}$ is even about $S$, uniqueness for the
initial value problem implies that $w+\sigma v'$ is even about $S$.
Evaluating this symmetry at $2S+t$ and $-t$, and using that $w$ is
even about zero while $v'$ is odd and $2S$-periodic, we obtain
\begin{equation}
\label{w(t+2S)}
 w(t+2S)=w(t)-2\sigma v'(t) \qquad \text{ for all } t \in \R.
\end{equation}
Since $v'$ is bounded, this identity shows that $w$ can only grow by a fixed amount over an interval of length $2S$. Iterating this gives $w(t)=\mathcal O(1+|t|)$. In particular, $w$ grows subexponentially. 

Hence we can apply Proposition~\ref{proposition:w_equiv_0} 
to deduce $w\equiv0$. It follows that $\beta_j=w^{(2j)}(0)=0$ for every $j=1,...,k-1$. Moreover, \eqref{w(t+2S)} gives $\sigma v'\equiv0$, and since $v' \not \equiv 0$, we obtain $\sigma=0$. In conclusion, $(\beta, \sigma) = (0,0)$. Thus we have shown that $\partial_{(b,s)} F(\eps, b_*,S)$ is invertible. 

The implicit function theorem now gives continuously differentiable
functions $b(\eta)$ and $s(\eta)$ near $\eps$ such that
$b(\eps)=b_*$, $s(\eps)=S$, and $F(\eta,b(\eta),s(\eta))=0$.
Write $y_\eta=y(\cdot;\eta,b(\eta))$. By construction, its odd derivatives up to order $2k-1$ vanish at both $0$ and $s(\eta)$. Reflection about
these two points therefore extends $y_\eta$ to a positive
$2s(\eta)$-periodic solution. By
Theorem~\ref{theorem:two_IV_uniqueness}, since $y_\eta(0) = v_\eta(0) = \eta$ and $y_\eta'(0) = v_\eta'(0) = 0$, we must have $y_\eta \equiv v_\eta$. In particular, the initial data  of $v_\eta$ depend continuously
differentiably on $\eta$. Smooth dependence for the differential equation on each compact time interval therefore gives continuous differentiability of $\eta \mapsto v_\eta$ into $C^{2k}_{\loc}(\R)$.

It remains to verify that $2s(\eta)$ coincides with the fundamental period $T_\eta$ of
$v_\eta$. Indeed, from the elementary fact that the fundamental
period is lower semicontinuous under locally uniform convergence to a non-constant function $v_\eps$, we have
\[
    \liminf_{\eta\to\eps} T_\eta \geq T_\eps.
\]
Since $s(\eta)\to T_\eps/2$, it follows that $s(\eta)<T_\eta$ for
$\eta$ sufficiently close to $\eps$. On the other hand, since $v_\eta$ is $2s(\eta)$-periodic, $2s(\eta)$ is a positive
integer multiple of $T_\eta$. So necessarily $2s(\eta)=T_\eta$.
\end{proof}

\subsection{Nondegeneracy for $\eps \in (0, \eps_0)$}

In this subsection, we prove assertion (ii) of Theorem \ref{thm:nondegeneracy}. Throughout, let us fix an $\eps \in (0, \eps_0)$. Also assume for now that $\tau=0$. Write $r=e^t$ and
$w(t,\theta)=r^{a_0}\phi(r\theta)$, with $a_0$ as in \eqref{P_def}.
For each $\ell\geq0$, let $Y_\ell$ be any real spherical harmonic of
degree $\ell$, normalized in $L^2(\Sph^{n-1})$, and set
\[
    w_\ell(t)=\int_{\Sph^{n-1}}w(t,\theta)Y_\ell(\theta)\,d\theta.
\]
By the spherical harmonic decomposition of $(-\Delta)^k$ in logarithmic
coordinates \cite[Lemma~2]{EK}, we have
\[
    r^{a_0+2k}\int_{\Sph^{n-1}}
    (-\Delta)^k\phi(r\theta)Y_\ell(\theta)\,d\theta
    = \mathcal P_\ell w_\ell(t),
    \qquad
    \mathcal P_\ell
    :=\prod_{j=0}^{k-1}
    \left(-\frac{d^2}{dt^2}+(a_j+\ell)^2\right).
\]
Since $u_{\eps,0}$ is radial and
$r^{2k}u_{\eps,0}(r)^{p-1}=v_\eps(t)^{p-1}$, projecting
\eqref{yamabe_k_linearized} onto $Y_\ell$ gives
\begin{equation}
\label{linearized_ODE_ell}
    \mathcal P_\ell w_\ell=q w_\ell \quad\text{on }\R,
    \qquad q=pv_\eps^{p-1}.
\end{equation}
In particular, the radial mode satisfies \eqref{linearized_ODE_ell}
with $\mathcal P_0=\mathcal P$, and the coefficient $q$ is the same in every angular degree.

Assertion (ii) of Theorem \ref{thm:nondegeneracy} then follows if we can prove the following equivalent statement about solutions to \eqref{linearized_ODE_ell}. 

\begin{proposition}
\label{proposition:nondegeneracy_modes}
Let $\eps \in (0, \eps_0)$. For some integer $\ell \geq 0$, let $w_\ell \in C^{2k}(\R)$ be a solution to \eqref{linearized_ODE_ell} such that 
for every $\delta>0$ and some $C_\delta<\infty$,
\begin{equation}
\label{subexp_prop}
|w_\ell(t)|\leq C_\delta e^{\delta|t|}
    \qquad\text{for all }t\in\R.
\end{equation}
    
\begin{itemize}
\item If $\ell =0$, then $w_\ell$ is a linear combination of $v_\eps'$ and $\partial_\eps v_\eps$. 

\item If $\ell \geq 1$, then $w_\ell \equiv 0$. 
\end{itemize}
\end{proposition}

Indeed, if $\varphi$ is a solution to \eqref{yamabe_k_linearized} as in Theorem \ref{thm:nondegeneracy} with $u_{\eps, \tau}$ for some $\tau \in \R$, then for any $\ell \geq 0$ the coefficient $\tilde{w}_\ell(t) = w_\ell(t - \tau)$ of the shifted function $\tilde{w}(t, \theta) =w(t - \tau, \theta)$ solves \eqref{linearized_ODE_ell}.  Assumption \eqref{subexp} implies by Cauchy-Schwarz that \eqref{subexp_prop} holds for every $\tilde{w}_\ell$. By Proposition \ref{proposition:nondegeneracy_modes} it thus follows that 
\[
    \tilde{w}(t,\theta)=c_1v_\eps'(t)+c_2\partial_\eps v_\eps(t)
    \qquad\text{for some }c_1,c_2\in\R.
\]
Notice that $\partial_\eps v_\eps$ is well-defined thanks to Proposition \ref{proposition:differentiable}. 
Returning to the original variables gives
\[
    \phi(x)=c_1\partial_\tau u_{\eps,\tau}(x)
           +c_2\partial_\eps u_{\eps,\tau}(x).
\]
Thus assertion (ii) of Theorem \ref{thm:nondegeneracy} is proved. 

It remains to prove Proposition \ref{proposition:nondegeneracy_modes}.

The following strict minimum principle for exponentially growing functions will be useful in the following.

\begin{lemma}[Strict minimum principle]
\label{lem:strict-minimum-principle}
Let $k\geq1$, let $b_1,\ldots,b_k>0$, and set
\[
    L_j=b_j^2-\frac{d^2}{dt^2},
    \qquad
    \mathcal L=L_k\cdots L_1.
\]
Suppose that $\psi\in C^{2k}(\R)$ satisfies
\[
    \mathcal L\psi\geq0 \quad\text{on }\R,
    \qquad
    \psi(t)=\mathcal O(e^{\gamma|t|}) \quad\text{as }|t|\to\infty
\]
for some $0\leq\gamma<\min_{1\leq j\leq k}b_j$.
Then either $\psi\equiv0$ or $\psi>0$ on $\R$.
\end{lemma}

\begin{proof}
We first record the second-order argument. Suppose that $b>\gamma$,
that $w(t)=\mathcal O(e^{\gamma|t|})$, and that $b^2w-w''\geq0$.
For every $\eta>0$, the function
\[
    w_\eta(t)=w(t)+\eta\cosh(bt)
\]
is positive for all sufficiently large $|t|$ and satisfies
$b^2w_\eta-w_\eta''\geq0$. At a negative minimum this inequality
would be violated. Thus $w_\eta\geq0$, and letting $\eta\downarrow0$
gives $w\geq0$.

We next apply this observation successively to the factors of
$\mathcal L$. To justify the iteration using only the assumed growth
of $\psi$, let $\psi_\varepsilon=\psi*\rho_\varepsilon$, where
$\rho_\varepsilon$ is a nonnegative, compactly supported standard
mollifier. For fixed $\varepsilon>0$, every derivative of
$\psi_\varepsilon$ is $\mathcal O(e^{\gamma|t|})$, as one sees by
letting the derivatives fall on $\rho_\varepsilon$. Moreover,
\[
    \mathcal L\psi_\varepsilon
    =(\mathcal L\psi)*\rho_\varepsilon\geq0.
\]
Applying the second-order argument first to $L_k$ and then
successively to $L_{k-1},\ldots,L_1$, we obtain
\[
    L_j\cdots L_1\psi_\varepsilon\geq0
    \quad (1\leq j\leq k),
    \qquad
    \psi_\varepsilon\geq0.
\]
Letting $\varepsilon\downarrow0$ gives, in particular, $\psi\geq0$
and $L_1\psi\geq0$ on $\R$. By the one-dimensional strong maximum
principle \cite[Chapter~1, Theorem~3]{PW}, either $\psi>0$ on $\R$
or $\psi\equiv0$.
\end{proof}

As another important preliminary step, we record the following explicit solutions to the linearized equation \eqref{linearized_ODE_ell}. 

\begin{lemma}
\label{lemma:explicit_lin_sol}
Let $\eps \in (0, \eps_0)$ and let $a_0$ be as in \eqref{P_def}
\begin{enumerate}[(i)]
\item If $\ell = 0$, then $w_1(t) = v_\eps'(t)$ and $w_2(t) = \partial_\eps v_\eps(t)$ solve \eqref{linearized_ODE_ell}. Moreover, $w_1$ is bounded and there is $C < \infty$ such that $|w_2(t)| \leq C (1 + |t|)$ for all $t \in \R$.

\item If $\ell = 1$, then $h_+(t) = e^t (a_0 v + v')$ and $h_-(t) = e^{-t} (a_0 v - v')$ solve \eqref{linearized_ODE_ell}. Moreover, $\mathcal P_\ell h_\pm \geq \mathcal P_1 h_\pm$ for every $\ell \geq 1$. 
\end{enumerate}
\end{lemma}

\begin{proof}
For (i), this follows directly by differentiating the ODE $\mathcal P_0 v_\eps(t) = v_\eps^{p}(t)$ with respect to $\eps$ and $t$. Differentiation with respect to $\eps$ is allowed thanks to Proposition \ref{proposition:differentiable}. 

Clearly, $w_1$ is periodic and hence bounded. It remains to show that $w_2$ is at most linearly growing: 
Differentiating the periodicity identity
$v_\eps(t+T_\eps)=v_\eps(t)$ with respect to $\eps$ and using the
periodicity of $v_\eps'$ gives
\[
    w_2(t+T_\eps)=w_2(t)-T_\eps'v_\eps'(t).
\]
It follows that the function
\[
    t\longmapsto w_2(t)+\frac{T_\eps'}{T_\eps}\,t\,v_\eps'(t)
\]
is $T_\eps$-periodic and hence bounded. Since $v_\eps'$ and $T_\eps'$ (by Proposition \ref{proposition:differentiable}) are bounded
as well, there exists $C=C(\eps)<\infty$ such that
\[
    |w_2(t)|\leq C(1+|t|) \qquad\text{for all }t\in\R.
\]

To prove (ii), write $u=u_{\eps,0}$. By translation invariance, $-\partial_{x_1}u$
solves the linearized equation \eqref{yamabe_k_linearized}. Writing
$x=r\theta$ and $t=\ln r$, in Emden-Fowler coordinates $-\partial_{x_1} u$ becomes
\[
    -r^{a_0}\partial_{x_1}u(r\theta)
    =e^{-t}\bigl(a_0v_\eps(t)-v_\eps'(t)\bigr)\theta_1
    =h_-(t)\theta_1.
\]
Since $\theta\mapsto\theta_1$ is a spherical harmonic of degree one,
this means $\mathcal P_1h_-=qh_-$.
Finally, since $q$ is even and $\mathcal P_1$ contains only even order derivatives, the same equation also holds for $h_+(t)=h_-(-t)$.

It remains to show that $\mathcal P_\ell h_+\geq\mathcal P_1h_+=qh_+$
for every $\ell\geq1$. (The assertion for $h_-$ follows again from the invariance of the equation under $t \mapsto -t$.) 
To do so, we will show that we can increase the constants in the factors of $\mathcal P_m$ from $(a_j + 1)^2$ (corresponding to $m = 1$) to $(a_j + \ell)^2$ (corresponding to $m=\ell$) one at a time and obtain the desired inequality at each step. We thus  set 
\[ L_{i,d} := -\frac{d^2}{dt^2} + (a_i + d)^2, \qquad i = 0,...,k-1, \quad d \in \R \]
so that for every $\ell \geq 1$ the $L_{i,\ell}$ are the factors of $\mathcal P_\ell$. We then define the intermediate operators arising in this procedure by
\[
    Q_j
    :=\left(\prod_{i=0}^{j-1}L_{i,\ell}\right)
      \left(\prod_{i=j}^{k-1}L_{i,1}\right),, \qquad j = 0,...,k,
\]
so that $Q_0=\mathcal P_1$
and $Q_k=\mathcal P_\ell$. We prove by induction on $j$ that
\begin{equation}
\label{Qj_induction}
    Q_jh_+\geq qh_+>0 \qquad\text{on }\R.
\end{equation}
For $j=0$ this follows from $\mathcal P_1h_+=qh_+$. Notice that $h_+ > 0$ as a consequence of Theorem \ref{theorem:shooting}. 

Suppose the assertion \eqref{Qj_induction} holds for some $j<k$. Let $A_j$ be the
product obtained from $Q_j$ by omitting $L_{j,1}$. Since the factors
commute, we have
\[
    Q_j=L_{j,1}A_j, \qquad Q_{j+1}=L_{j,\ell}A_j.
\]
By the induction hypothesis,
\[
    L_{j,1}(A_jh_+)=Q_jh_+\geq qh_+>0.
\]
Moreover, $A_jh_+$ is $e^t$ times a smooth periodic function,
and hence grows like $\mathcal O(e^{|t|})$ as $|t| \to \infty$. Since $a_j+1>1$,
Lemma~\ref{lem:strict-minimum-principle} gives $A_jh_+>0$.
It follows that
\[
    Q_{j+1}h_+
    =Q_jh_+
     +\bigl((a_j+\ell)^2-(a_j+1)^2\bigr)A_jh_+
    \geq Q_jh_+\geq qh_+,
\]
that is, \eqref{Qj_induction} with $j+1$. 
This completes the induction step. Taking $j=k$ gives
$\mathcal P_\ell h_+\geq\mathcal P_1h_+$.
\end{proof}

With Lemmas \ref{lemma:explicit_lin_sol} and \ref{lem:strict-minimum-principle} at our disposition we can complete the proof of Proposition \ref{proposition:nondegeneracy_modes}. Here is where the uniqueness statement we proved earlier in Proposition \ref{proposition:w_equiv_0} will play a crucial role. 

\begin{proof}
[Proof of Proposition \ref{proposition:nondegeneracy_modes}]
We consider $\ell = 0$ and $\ell \geq 1$ separately. 

\textit{Case 1: $\ell = 0$. }
In case $\ell = 0$, by Lemma \ref{lemma:explicit_lin_sol} we know that there are two explicit subexponentially growing solutions $w_1 = v_\eps'$ and $w_2 = \partial_\eps v_\eps$. Moreover, we have $(w_1(0), w_1'(0)) = (0, v_\eps''(0))$ and $(w_2(0), w_2'(0)) = (1, 0)$. Recall that $v_\eps''(0) > 0$ by Lemma \ref{lemma:nondegenerate_minimum}.

Let ${w}$ be another subexponentially growing solution of $\mathcal P w = qw$. By the above, we can choose $c_1, c_2 \in \R$ such that $\tilde{w}:= {w} - c_1 w_1 - c_2 w_2$ has initial values $\tilde{w}(0) = \tilde{w}'(0) = 0$. Moreover, $\tilde{w}$ is still subexponentially growing. By Remark \ref{remark_subexp}, Proposition \ref{proposition:w_equiv_0} still applies to give $\tilde{w} \equiv 0$. Hence $w$ is a linear combination of $v_\eps'$ and $\partial_\eps v_\eps$, as we intended to show.

\textit{Case 2: $\ell \geq 1$.} Suppose by contradiction that $w \not \equiv 0$ is a subexponential solution to \eqref{linearized_ODE_ell} with $\ell \geq 1$. We are going to find a contradiction by using an iterated comparison argument for the second-order operators $-\frac{d^2}{dt^2} + (a_j + \ell)^2$. The function we compare with is the function 
\[ H := h_+ + h_-. \]
Since $|v'| < a_0 v$ by Theorem \ref{theorem:shooting}, the factors $a_0v \pm v'$ in $h_\pm$ are uniformly positive. Hence $H$ is positive and grows like $e^{|t|}$ as $|t| \to \infty$. Since $w$ is subexponential, the function $\frac{|w(t)|}{H(t)}$ goes to zero as $|t| \to \infty$. In particular, the supremum 
\[ M := \sup_\R \frac{|w(t)|}{H(t)} > 0 \]
is attained at some $t_0 \in \R$. Up to replacing $w$ by $-w$, we may assume that $M= \frac{w(t_0)}{H(t_0)}$. Hence, the function 
\[ \psi(t) := M H(t) - w(t) \]
has a global minimum in $t= t_0$, with $\psi(t_0) = 0$. Moreover, by Lemma \ref{lemma:explicit_lin_sol} we have 
\[ \mathcal P_\ell \psi = M \mathcal P_\ell H - \mathcal P_\ell w \geq M \mathcal P_1 H - q w = M q H - qw = q \psi \geq 0. \]
 Since $\psi = \mathcal O(e^{|t|})$ and $(a_j + \ell)^2 > 1$ for all $j=0,...,k-1$ and $\ell \geq 1$, the strict minimum principle from Lemma \ref{lem:strict-minimum-principle} applies to give $\psi \equiv 0$. But this is impossible because $H$ grows exponentially as $|t| \to \infty$, while $w$ is subexponential. 
\end{proof}

\begin{remark}
\label{remark:ellgeq2}
For $\ell \geq 2$, the above proof also works with the simpler choice $H = \cosh t$. Indeed, we have seen in Section \ref{section:shooting} that $v_\eps\leq A$,
where $A$ is the maximum of the spherical profile in
\eqref{spherical_solution}. Thus
\[
    q(t)\leq pA^{p-1}
    =\prod_{j=0}^{k-1}(a_j+1)(a_j+2)
    <\prod_{j=0}^{k-1}\bigl((a_j+\ell)^2-1\bigr)
    =\frac{\mathcal P_\ell H(t)}{H(t)}.
\]
In particular, $\mathcal P_\ell H \geq q H$ for all $\ell \geq 2$, replacing the corresponding assertion for $H = h_+ + h_-$ from Lemma \ref{lemma:explicit_lin_sol}. The rest of the proof then proceeds as before. 

In degree one, the same choice $H(t)=\cosh t$ gives
\[\mathcal P_1H=\bigl(\prod_{j=0}^{k-1}a_j(a_j+2)\bigr)H=pBH, \]
with $B$ as in \eqref{eps_0_def}. This is strictly smaller than $qH$ wherever $v_\eps>\eps_0$, so $H(t) = \cosh t$ is not a valid choice in our proof in the most critical case $\ell = 1$. 
\end{remark}

\subsection{Nondegeneracy for $\eps = \eps_0$}

In this subsection we give the proof of the remaining part of Theorem \ref{thm:nondegeneracy}, namely its assertion (iii). 

\begin{proof}[Proof of Theorem~\ref{thm:nondegeneracy}(iii)]
For $\eps=\eps_0$ we have $v_{\eps_0}\equiv\eps_0$ and hence
$q=p\eps_0^{p-1}=pB$. Thus every spherical harmonic coefficient
$w_\ell$ satisfies the constant-coefficient equation
$\mathcal P_\ell w_\ell=pB w_\ell$. Since $w_\ell$ has
subexponential growth at both ends, only characteristic roots with
zero real part can occur in its exponential-polynomial representation.
Writing such a root as $i\xi$, with $\xi\in\R$, we obtain the condition
\[
    \prod_{j=0}^{k-1}\bigl((a_j+\ell)^2+\xi^2\bigr)=pB.
\]

For $\ell\geq1$, this equation has no real solution $\xi$. Indeed,
using $a_j=a_0+2j$ and $p=(a_0+2k)/a_0$, we have
\[
    \prod_{j=0}^{k-1}(a_j+\ell)^2
    \geq \prod_{j=0}^{k-1}(a_j+1)^2
    > \prod_{j=0}^{k-1}a_j(a_j+2)
    = pB.
\]
Hence all spherical harmonic coefficients of positive degree vanish.

For $\ell=0$, the function
$\xi\mapsto\prod_{j=0}^{k-1}(a_j^2+\xi^2)$ equals $B<pB$ at zero,
has positive derivative for $\xi>0$, and tends to infinity as
$\xi\to\infty$. The only characteristic roots on the imaginary axis
are therefore $i\omega$ and $-i\omega$, and both are simple. It
follows that the radial coefficient is a linear combination of
$\cos(\omega t)$ and $\sin(\omega t)$. Returning to
$t=\ln|x|$ and multiplying by $|x|^{-a_0}$ gives precisely the
two functions in~(iii).
\end{proof}

%%%%%%%%%%%%%%%%%%%%%%%%%%%%%%%%%%%%%%%%%%%
%%%%%%%%%%%%%%%%%%%%%%%%%%%%%%%%%%%%%%%%%%%

\end{document}